\documentclass[11pt,a4paper]{article}
\usepackage[T1]{fontenc}
\usepackage[utf8]{inputenc}
\usepackage{lmodern}
\usepackage[margin=28mm,top=27mm,bottom=29mm]{geometry}
\usepackage{amsmath,amsthm,amssymb,mathtools,booktabs,microtype}
\usepackage{xcolor,tikz}
\usetikzlibrary{arrows.meta}
\definecolor{ink}{RGB}{15,65,101}
\usepackage[unicode,colorlinks,linkcolor=ink,citecolor=ink,urlcolor=ink]{hyperref}
\hypersetup{pdftitle={Independent sets of density greater than 22/49 in subcubic graphs of large girth},
pdfauthor={Endre Csóka and Balázs Gerencsér}}
\newtheorem{theorem}{Theorem}[section]
\newtheorem{proposition}[theorem]{Proposition}
\newtheorem{lemma}[theorem]{Lemma}
\newtheorem{corollary}[theorem]{Corollary}
\theoremstyle{definition}

\theoremstyle{remark}
\newtheorem{remark}[theorem]{Remark}
\numberwithin{equation}{section}
\newcommand{\T}{\mathbb T_3}
\newcommand{\R}{\mathbb R}

\newcommand{\EE}{\mathbb E}
\newcommand{\PP}{\mathbb P}
\newcommand{\1}{\mathbf 1}
\newcommand{\D}{\mathrm d}
\newcommand{\st}{^{*}}
\newcommand{\cD}{\mathcal D}
\newcommand{\cF}{\mathcal F}
\newcommand{\cH}{\mathcal H}
\newcommand{\cP}{\mathcal P}
\newcommand{\cE}{\mathcal E}
\newcommand{\cS}{\mathcal S}

\newcommand{\diag}{\operatorname{diag}}
\newcommand{\dist}{\operatorname{dist}}
\newcommand{\mc}{\operatorname{mc}}
\newcommand{\tr}{^{\mathsf T}}

\newcommand{\doi}[1]{\href{https://doi.org/#1}{doi:\nolinkurl{#1}}}
\newcommand{\arx}[1]{\href{https://arxiv.org/abs/#1}{arXiv:\nolinkurl{#1}}}
\newcommand{\file}[1]{\texttt{\detokenize{#1}}}
\newcommand{\decision}{\mathsf a}

\allowdisplaybreaks[1]
\title{\bfseries Independent sets of density greater than \(22/49\)\\
in subcubic graphs of large girth}
\author{Endre Csóka\textsuperscript{1,2}\thanks{Endre Csóka was supported by the National Research, Development and Innovation Office (NRDI) under grant KKP~138270.}\qquad Balázs Gerencsér\textsuperscript{1,2}\\[0.6em]
  \normalsize \textsuperscript{1}\,Alfréd Rényi Institute of Mathematics, Budapest, Hungary\\
  \normalsize \textsuperscript{2}\,ELTE Eötvös Loránd University, Budapest, Hungary}
\date{}
\begin{document}
\maketitle
\begin{abstract}
Every finite graph of maximum degree at most three and sufficiently large girth has a random independent set that includes each vertex with probability greater than \(22/49\approx 0.44897959\). In particular, every such graph has fractional chromatic number less than \(49/22\).
\end{abstract}

\section{Introduction}

How large an independent set can one find by examining a bounded neighbourhood of each vertex of a cubic graph? When the girth is large, this question leads to processes on the infinite cubic tree \(\T\). A \emph{factor of IID} on the tree is a measurable function of independent uniform \([0,1]\) labels at the vertices, commuting with all automorphisms. A \emph{block factor} of radius \(r\) uses only the labelled radius-\(r\) ball at each vertex. We call the probability that a fixed vertex belongs to an invariant random independent set its \emph{density}.

\begin{theorem}\label{main}
There is a factor of IID independent set on \(\T\) of density \(s>22/49\). For every \(\varepsilon>0\) there is a block factor independent set of density at least \(s-\varepsilon\).
\end{theorem}

A graph is subcubic if every vertex has degree at most three. We consider simple graphs, and give forests infinite girth.
\begin{corollary}\label{finite}
There are \(g_0<\infty\) and \(c>22/49\) such that every finite subcubic graph \(G\) of girth at least \(g_0\) has a random independent set with inclusion probability \(c\) at each vertex. Consequently
\[
     \alpha(G)\ge c\,|V(G)|,\qquad
     \chi_f(G)\le 1/c <49/22.
\]
For any nonnegative vertex weights there is an independent set carrying at least \(c\) times the total weight.
\end{corollary}

\begin{proof}[Deduction from Theorem~\ref{main}]
Take a block factor of density \(c>22/49\). For each missing incidence at a vertex of \(G\), attach a new infinite rooted binary tree by joining its root to that vertex. This gives a cubic graph, preserving the girth. For large enough girth the labelled neighbourhood of every edge out to the radius of the block factor has exactly the law on \(\T\). For instance, take \(g_0=2r+3\) for a block factor of radius \(r\). Grow the two rooted halves to depth \(r\) from a fixed edge. A collision, or any extra edge in their union, would give a cycle of length at most \(2r+2\). Apply the rule and restrict to \(G\). Only a finite part of the attached trees is used. Expectation gives the weighted assertion. Giving each independent set its probability divided by \(c\) as fractional colouring weight proves the bound on \(\chi_f\).
\end{proof}

The proof gives no explicit numerical value of \(g_0\). The approximation of the starting process in Section~\ref{innovations} and the block approximation at the end of Section~\ref{certificate} are qualitative. Even the subsequent message contractions can be slow, as indicated by the bounds below. There is an exhaustive search in principle. Enumerate all radii and all symmetric binary rules on balls with uniform labels from finite dyadic alphabets. Delete both ends of each conflict and evaluate the resulting rational density by enumeration. This search terminates above \(22/49\) since any fixed block factor can be approximated in probability by such rules before deletion, using conditional means on finer dyadic grids. The loss is at most four times the approximation error.
Also, if a sequence of cubic graphs converges locally to \(\T\), its lower limiting independence ratio is at least \(s\). For each fixed rule, suppress every output whose ball of radius \(r+1\) is not a tree. The fraction suppressed tends to zero, and each remaining edge has the required joint law before suppression. Then let the error tend to zero. This applies in probability to uniform random simple cubic graphs. The local convergence of the unlabelled graphs alone would not supply a factor representation for an arbitrary starting spin field.

\subsection{Background and method}

Hoppen and Wormald~\cite{HW} developed a general framework for transferring local algorithms between random regular graphs and graphs of large girth. Csóka, Gerencsér, Harangi and Virág~\cite{CGHV} used invariant Gaussian processes to obtain the cubic lower bound \(0.4361\). A different algorithm of Csóka~\cite{Cs} gives \(0.445327\). For comparison, Harangi~\cite{Har} obtains upper bounds below \(0.45079\) for the limiting independence ratio of random cubic graphs. We use these numbers for context only.

Two ideas motivate the construction. First, the spatial structure of an initial independent set can be exploited to improve its density. Gerencsér and Harangi~\cite{GH} use a second moment argument to obtain a particular Markov structure on random regular graphs, followed by local modifications. Here we generate our starting process directly from independent labels on the tree. Its dependence already shows up among the three neighbours of a vertex.

Second, an earlier admission procedure of the authors~\cite{CG} considers the loss imposed on a branch by taking a vertex into an independent set. On a finite tree, let the loss on a rooted branch be the difference between the maximum independent set size in the branch and the maximum when its root is forbidden. This difference is zero or one. It is one precisely when both child losses are zero, with the same rule for fewer children. We reuse this recursion on changing sets of eligible vertices. The intermediate decisions are provisional. The output comes from the last round alone.

\subsection{Structure of the proof}

Section~\ref{start} defines the starting law. Sections~\ref{warnings}--\ref{certificate} derive the message rules and the finite numerical tests, assuming the factor property of that law. For a small instance, Section~\ref{short} gives a five-round rule of density above \(0.447075\) which needs no large data files. Sections~\ref{criterion}--\ref{bernstein} prove the factor property independently of the message calculations. The two parts use different certificates. The first is a list of intervals and positive vectors for finite polynomial maps. The second consists of thirty triples of integers giving a metric and two auxiliary matrix functions. Section~\ref{reproduce} describes the data and the programs.

All random variables used in the constructions can be obtained from independent vertex labels by splitting a uniform label into countably many independent uniforms. We use fresh coordinates whenever new randomization is called for.

\section{A process separated by edges}\label{start}

Let \(X_v\in\{0,1\}\) denote vacancy or occupation. Set
\begin{equation}\label{params}
 q=\frac{37}{50},\qquad
 (w_0,w_1,w_2,w_3)=\frac{1}{2500000}(43563,101647,403143,942067).
\end{equation}
The identities \(\sum_{i=0}^3\binom3i w_i=1\) and \(w_1+2w_2+w_3=q\) will be used repeatedly.
Choose a root and occupy it with probability \(q/(1+q)=37/87\). An occupied vertex has only vacant neighbours. Conditional on a vacant root, a \emph{specified ordered} word of its three neighbour spins containing \(i\) ones has probability \(w_i\).

A directed edge is in state \(A=00\), \(B=01\) or \(C=10\) in the order in which the endpoints are traversed. Given a parent and child in state \(B\), both successors are vacant. Given state \((a,0)\), draw the two successor spins \(i,j\) jointly with probabilities
\begin{equation}\label{children}
                 \frac{w_{a+i+j}}{d_a},\qquad d_0=1-q,\quad d_1=q .
\end{equation}
The draws at distinct vertices of the same generation are independent given the generations already exposed. Write
\[
                        \pi=\frac{1}{1+q}(1-q,q,q)
\]
for the row vector of directed edge probabilities. Interchanging \(B\) and \(C\) preserves \(\pi\).

A \emph{star} here consists of a vertex and its three neighbours with their spins. Given the two spins on an edge incident with the root, the two sides are independent and both are generated away from the edge by~\eqref{children} and the rule for an occupied vertex. Hence moving the root across the edge leaves the law unchanged. The symmetry in neighbours now gives invariance under all automorphisms. For a finite connected set of centres the probability of a consistent assignment of their stars is
\begin{equation}\label{factorization}
 \frac{\prod_{\text{centres }v}\PP(\text{specified star at }v)}
      {\prod_{\text{internal edges }e}\pi_{\text{specified state at }e}} .
\end{equation}
Indeed, expose the centres in connected order. Each new star is conditioned on the two spins of its connecting edge. By the same construction, conditional on the full labelled star at a centre, the three branches beyond it are independent.

Conditioning just on vacancy gives a different result. For distinct neighbours \(u,v\) of \(o\),
\[
 \PP(X_u=1\mid X_o=0)=q,\qquad
 \PP(X_u=1\mid X_o=X_v=0)=\frac{w_1+w_2}{1-q}=\frac{3883}{5000}.
\]
In particular, conditional independence given \(X_o\) would give incorrect probabilities even on a single star.

\begin{proposition}\label{input}
The entire spin process specified by~\eqref{params} and~\eqref{children} is a factor of IID.
\end{proposition}

The proof occupies Sections~\ref{criterion}--\ref{bernstein}. One reason to use the extra dependence is the correlation bound of Backhausz, Szegedy and Virág~\cite{BSV}. For the vertex Markov chain with independent successors given their parent and the same transition \(0\to 1\) of probability \(q\), the absolute correlation at distance \(r\) is \(q^r\). The factor bound \((1+r/3)2^{-r/2}\) for degree three would force \(q\le 1/\sqrt2\), which excludes~\eqref{params} for that chain.

For comparison, write \(u=(w_1+w_2)/(1-q)\) and \(v=(w_2+w_3)/q\). Along a path our edge states in the order \(A,B,C\) have transition matrix
\[
 P_0=\begin{pmatrix}1-u&u&0\\0&0&1\\1-v&v&0\end{pmatrix}.
\]
The two nonconstant eigenvalues are the negatives of the roots of \(x^2-ux+u-v\). They round to \(-0.706604\) and \(-0.069996\), so the larger modulus falls just below \(1/\sqrt2\). Its square, rounding to \(0.499289\), is a lower bound for the parameter \(\rho\) of Proposition~\ref{criterionprop}. Indeed, take \(L=z=\1\) in~\eqref{future}. Here \(T_z=P_0\), \(t=1\) and the differential of normalization on \(\pi h=0\) acts by \(P_0\). Test the inequality on an eigenvector in that plane. This explains part of the narrow range for \(\rho\). The path eigenvalues alone do not prove Proposition~\ref{input}.

\section{One round of messages}\label{warnings}

\subsection{Data at vertices and edges}

We work with an invariant decoration of \(\T\). A \emph{port} is an edge viewed from one of its endpoints. Its type \(e\) includes information shared with its opposite port, whose type is \(e\st\). Reversal is an involution. At any one stage there are finitely many types. A star \(t\) now contains the three port types and the previous local history. We use the following two properties of the decoration.
\begin{enumerate}
\item Given a port type, the data on the two sides of the edge are independent.
\item Given a star with its data assigned to specified neighbours, the three opposite branches are independent. The conditional law in each of these branches depends on the specified star only through the corresponding port type.
\end{enumerate}
Here each side includes all decorated vertices on its side of the cut. In the initial process the port type consists of both spins with the observing endpoint first. Both properties follow from Section~\ref{start}. These are statements about the decoration. An underlying IID representation need not have any separation property after conditioning on the decoration.

Write \(\mu_e=\mu_{e\st}\) for the probability of type \(e\) at a uniformly chosen port, and \(w(t)\) for the mass of a star up to permutation of its arms. We use positive-mass types. For a representative star, denote its types by \(e_1,e_2,e_3\). Summing over ports counts repeated occurrences.

A table specifies numbers \(f_t,s_t\ge0\), \(f_t+s_t\le1\). Given all old data, draw the actions at different vertices independently. Action \(0\) pins the outgoing bits to zero, action \(1\) leaves a vertex free, and action \(2\) pins the outgoing bits to one. The probabilities are respectively \(1-f_t-s_t,f_t,s_t\). A star missing from a table is omitted permanently and always sends zero. Even for such stars we keep the actual history for defining the underlying full law. A listed star given action zero may be free again later.

Let \(c_1,c_2,c_3\) denote incoming bits at the centre, and \(b_i\) the bit it sends through port \(i\). For action \(\decision\) set
\begin{equation}\label{loss}
 b_i=\begin{cases}
 0&\decision=0,\\
 \prod_{j\ne i}(1-c_j)&\decision=1,\\
 1&\decision=2 .
 \end{cases}
\end{equation}
Throughout a round the table and vertex actions are fixed. Equation~\eqref{loss} is a simultaneous recursion on the tree.

\subsection{A stable marginal equation}

For possible conditional incoming probabilities \(p_e\) define
\begin{equation}\label{map}
 P_e(p)=\frac{1}{3\mu_e}
   \sum_{t,i:\,e_i=e\st}w(t)
         \left(s_t+f_t\prod_{j\ne i}(1-p_{e_j})\right),
 \qquad J(p)=-P'(p).
\end{equation}
The sum runs over listed stars. Each occurrence on the sending side has weight \(w(t)/(3\mu_e)\) by choosing a uniform port and reversing it. Omitted stars still contribute to \(\mu_e\). The map sends the unit cube into itself and reverses the coordinatewise order. \(J\) is entrywise nonnegative.

\begin{lemma}\label{stable}
Suppose \(P(p)=p\) in the unit cube and, for some positive vector \(v\) and \(\theta<1\),
\begin{equation}\label{rho}
                           J(p)v\le\theta v .
\end{equation}
Equation~\eqref{loss} admits an equivariant solution with incoming probabilities \(p_e\). Each directed bit is a function of its port type and the decorated sending half with its fresh randomness. For a factor of IID input, the solution is a factor of IID.
\end{lemma}

\begin{proof}
At depth zero send a bit with success probability \(p_e\) for the type at the receiving end. A fresh uniform at the sender suffices, even if it is reused for different recipients. At depth \(r+1\) apply~\eqref{loss} to the depth \(r\) messages, using the same action and the same depth-zero randomness throughout. Every directed bit uses only its type and data on its sending side. For one sender, incoming bits from different children use disjoint branches. The two separation properties and~\eqref{map} therefore keep the marginal \(p_e\) at every depth.

Let \(\Delta_e(r)\) be the conditional probability of a disagreement between depths \(r\) and \(r+1\) at a port of type \(e\). At a free sender replace the two relevant incoming bits one at a time. When replacing input \(j\), a change in the output requires both a disagreement at \(j\) and a zero on the other input at its current depth. Given the old labelled star, \emph{pairs} of bits at consecutive depths in distinct child branches are independent, and the sender's fresh action is independent of them. The two depths in any one branch may be strongly dependent. A union bound gives
\[
 \Delta_e(r+1)\le
 \frac1{3\mu_e}\sum_{t,i:\, e_i=e\st}w(t) f_t
    \sum_{j\ne i}\Delta_{e_j}(r)
                       \prod_{k\ne i,j}(1-p_{e_k})
                =(J(p)\Delta(r))_e .
\]
Thus \(\Delta(r)\le\theta^r v/\min_e v_e\). Summability gives almost sure stabilization at every directed edge simultaneously. Use the limsup on each directed edge, so even the definition on exceptional inputs uses only the sending half and the port. On the common event of stabilization these are the limits, proving the recursion, the marginals and the claimed measurability.
\end{proof}

This is a coupling of consecutive depths with the prescribed boundary law. It makes no claim of stabilization for arbitrary boundary conditions. Related questions for recursive distributional equations are discussed by Aldous and Bandyopadhyay~\cite{AB}.

\subsection{What has to be retained}\label{refine}

Put \(B_x(1)=x\), \(B_x(0)=1-x\), and write \(r_t(a)\) for the action probabilities. The new star consists of the previous labelled star, its action and the three incoming bits. The outgoing bits are determined by these. The new port is \(E=(e,b,c)\), with reversal \(E\st=(e\st,c,b)\).

\begin{lemma}\label{lift}
The two separation properties hold for the new decoration. The updated masses satisfy
\begin{align}
 \mu'_{(e,b,c)}&=\mu_e B_{p_{e\st}}(b)B_{p_e}(c), \label{multiply}\\
 w'(t,a,\mathbf c)&=w(t)r_t(a)
              \prod_e\binom{n_e}{k_e}\prod_{i=1}^3 B_{p_{e_i}}(c_i).
                                                        \label{starprod}
\end{align}
In~\eqref{starprod} we sort the incoming bits within each group of \(n_e\) identical old ports, of which \(k_e\) receive a one.
\end{lemma}

\begin{proof}
Condition first on the old port type. The two bits are computed on separate halves, which are conditionally independent including their fresh variables. Fixing both bits restricts each half separately. All new data on either side can be reconstructed from that side and the incoming bit across the cut. Indeed the messages aimed towards the cut are available on the side itself. The other messages follow recursively away from the cut using~\eqref{loss}. This proves the first assertion about edges and~\eqref{multiply}.

Next condition on the old star with its arms assigned to the neighbours. Each incoming bit is computed on its own branch. Giving the central action and each of the incoming bits conditions the three branches separately. The \(i\)-th branch has its old conditional law restricted by its bit \(c_i\), and obtains the bit \(b_i\) from the centre. The reconstruction just described gives its new data. Their law depends only on \((e_i,b_i,c_i)\). The resulting product for specified neighbours yields~\eqref{starprod} after grouping equal ports. At the start the star is determined by its ports. At later stages each port retains its entire earlier type and both bits per round, and all centre actions are common to its arms. Hence permutations within equal old types preserve all previous arm data.
\end{proof}

Keeping just a free sender's output would be insufficient. For instance, for two independent fair inputs, given output zero the probability of two ones is \(1/3\), whereas the product of the conditional marginals is \(4/9\). The complete history of a port retains both directions at every earlier round.

\subsection{Resolving pairs}

For the output round there are only free vertices and vertices pinned to zero. Call an edge a \emph{pair} if it carries two ones. A pair endpoint is free and has just one incoming one, from its partner. In particular the pairs are disjoint.

\begin{lemma}\label{choice}
Under the hypotheses of Lemma~\ref{stable}, with \(s_t=0\) for all stars, an equivariant rule gives an independent set consisting of all free vertices with no incoming one and one endpoint of every pair. The rule uses only the decorated tree with its messages and fresh IID labels.
\end{lemma}

\begin{proof}
A free vertex with no incoming one sends one to all its neighbours. Two such vertices cannot be adjacent, and none can be adjacent to a pair endpoint. To handle edges between different pairs, call a transition through a vertex along a path \emph{pivotal} when the vertex is free and the input off the path is zero.

Fix an output edge of type \(e\) at the receiver. Starting at the sender, the expected number of nonbacktracking continuations into its half-tree with \(r\) successive pivotal transitions, given \(e\), is
\begin{equation}\label{pivotal}
                              (J(p)^r\1)_e .
\end{equation}
For a transition to child \(j\) the test uses only the central action and the off-path input. The continuation in child \(j\)'s branch is independent of these given the old labelled star. Summation over the two choices of \(j\) gives the row of \(J(p)\) in~\eqref{map}, proving~\eqref{pivotal} by induction. By~\eqref{rho} almost surely no such infinite path starts at any edge.

If \(x\) and \(y\) on different pairs are adjacent, with partners \(x'\) and \(y'\), draw arrows \(x\to y'\) and \(y\to x'\). An arrow path expands to a nonbacktracking path of alternating unpaired and paired edges in \(\T\). At every interior vertex the paired edge carries its unique incoming one. Thus each transition is pivotal. By local finiteness the maximum length \(h(x)\) of an arrow path starting at \(x\) is finite almost surely. On every pair choose the endpoint of smaller height, resolving equal heights by fresh continuous vertex labels. If \(x\) and \(y\) were both chosen, then
\[
                        h(x)>h(y')\ge h(y)>h(x')\ge h(x),
\]
a contradiction. The heights are measurable by finite path tests. Return the empty set on the invariant null event that any recursion fails, any height is infinite or any pair has identical tie-breaking labels.
\end{proof}

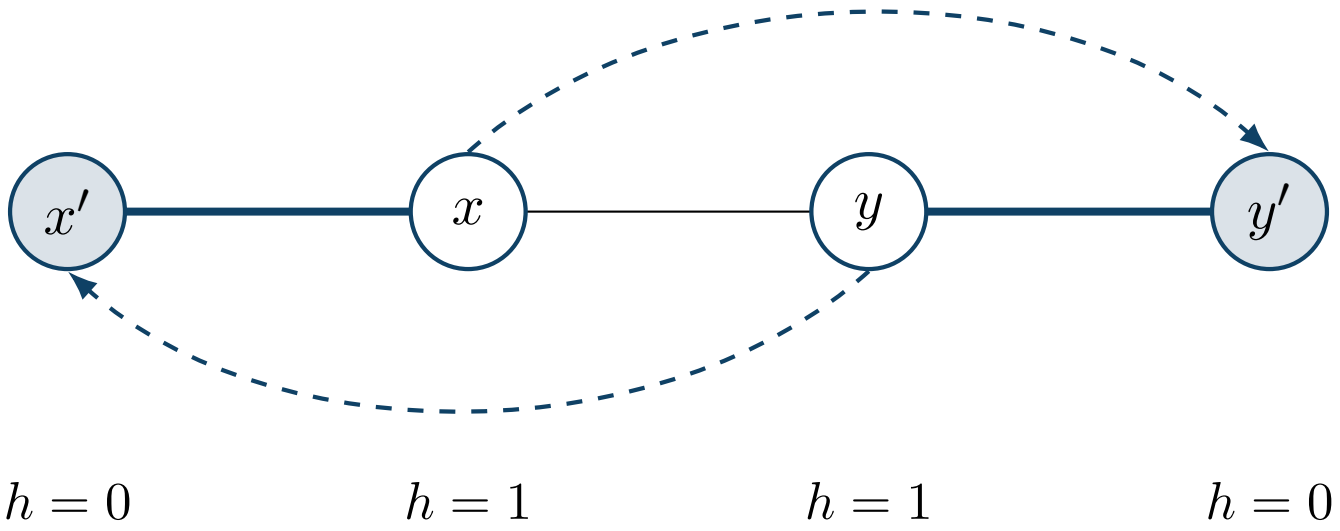
\begin{figure}[htbp]
\centering
\begin{tikzpicture}[x=2.65cm,y=1cm,pt/.style={draw=ink,circle,thick,fill=white,minimum size=7.6mm,inner sep=0pt}]
\draw[ink,line width=1.5pt] (0,0)--(1,0) (2,0)--(3,0);
\draw (1,0)--(2,0);
\node[pt,fill=ink!15] (xp) at (0,0) {\(x'\)};
\node[pt] (x) at (1,0) {\(x\)};
\node[pt] (y) at (2,0) {\(y\)};
\node[pt,fill=ink!15] (yp) at (3,0) {\(y'\)};
\draw[ink,dashed,thick,-{Latex[length=2mm]}] (x.north) to[out=42,in=138,looseness=.88] (yp.north);
\draw[ink,dashed,thick,-{Latex[length=2mm]}] (y.south) to[out=222,in=318,looseness=.88] (xp.south);
\foreach \i/\j in {0/0,1/1,2/1,3/0}
    \node[font=\small] at (\i,-1.91){\(h=\j\)};
\end{tikzpicture}
\caption{Four free vertices with the other neighbours pinned to zero. Thick edges are pairs. Dashed arrows give the implications for endpoint choices. The two shaded vertices have smaller height on their pairs.}\label{figpairs}
\end{figure}

The contribution of the pairs to the density is half the probability that a vertex is paired. Indeed exactly one of the two ends of a paired edge is selected, and an automorphism reversing this edge preserves the event of a pair and interchanges the two selection events. In the four-vertex path with all vertices free, the two outside edges are pairs. Choosing independently on these edges could select both middle vertices. The height comparison prevents this conflict, as in Figure~\ref{figpairs}.

\section{Fourteen rounds}\label{fourteen}

The first twelve rounds use tables as in Section~\ref{warnings}. Section~\ref{reproduce} specifies their encoding. To illustrate the convention, in the first table four of the five initial stars are always free. At a vacant centre with three occupied neighbours the probability of being free is \(270168832350446080/2^{60}\), and the remaining probability for this star is assigned to action zero. Later tables use all previous port data, including the bits at a vertex that was pinned.

For the last two rounds use the same deterministic update at each vertex listed in table twelve. A vertex is free if its preceding action was \(2\) or if at most one of its incoming bits was one in the preceding round. Otherwise it is pinned to zero. All permanently omitted vertices stay pinned to zero. In particular neither of the last two rounds has any pins to one.

\begin{remark}[A dependence test on the first three tables]\label{dep}
For these tables even the initial spins together with the most recent pair of bits do not suffice to separate the two halves. For example fix an edge with initial spins \(00\), on which both messages in round two are one. Leave round one unspecified. For a history \(E\) before round three let \(p_E\) be the incoming probability in that round. Average over the four possible round-one bit pairs, using the port masses from~\eqref{multiply} restricted to the event just specified and normalized to sum to one. Write this average as \(\langle\cdot\rangle\). The joint conditional probability of two ones in round three and the product of its conditional marginals are, respectively,
\[
      \langle p_E p_{E\st}\rangle\simeq 0.539728,\qquad
      \langle p_E\rangle\langle p_{E\st}\rangle\simeq 0.531905 .
\]
Their difference exceeds \(78/10000\). For this test \file{prefix.py} verifies the first three boxes in \file{prefix.txt} by~\eqref{check1}, enumerating ordered stars with the first arm distinguished. It then checks the inequality by rational intervals. This use of~\eqref{multiply} precedes averaging over histories.
\end{remark}

\subsection{One-sided masses}

For these calculations call round twelve time \(0\) and rounds thirteen and fourteen times \(1,2\). Use \(e,t,\mu_e,w(t)\) for the data just \emph{before} time \(0\). A length-\(j\) port history at a vertex is
\[
                 E=(e,(b^0,c^0),\ldots,(b^{j-1},c^{j-1})) .
\]
Here \(b\) is sent and \(c\) is received. Reversal exchanges the bits at every time and reverses the initial type. All words are retained as formal coordinates, including words with zero probability.

Think of prescribing the \(b\)'s to the opposite half-tree and asking for the \(c\)'s in return. This is a fixed sequence of inputs, as distinct from conditioning on a sequence of bits that actually occurred. Use \(Q_E\) for the mass of these responses, \(m_E\) for the part with a further incoming one and \(R_E=Q_E-m_E\) for the part with an incoming zero. We define these quantities algebraically and justify the interpretation on attainable histories below. At length zero put \(Q_e=1\), \(m_e=p_e\) from table twelve. Extend by
\begin{equation}\label{extend}
 Q_{E(b,c)}=\begin{cases}
          m_E& c=1,\\
          R_E& c=0 .
         \end{cases}
\end{equation}
The new input \(b\) has no effect on this weight. The response at the current time ignores that input, although a later response can depend on it.

Given \(t\), its initial action \(a\), and a \(j\)-by-three array of incoming bits on specified arms, compute every outgoing bit by~\eqref{loss} and each next action by the update above. Write \(E_1,E_2,E_3\) for the resulting histories viewed from the centre, and \(w=w(t)r_t(a)\). Let \(\cH_j\) consist of all such configurations, including a separate permanently zero action at omitted stars. For \(j=1,2\), let \(\cS_j\subset\cH_j\) contain just those free at time \(j\). Equal initial ports are distinguished when running over the arrays, so the \(2^{3j}\) arrays require no extra multiplicity.

For \(j=1,2\) solve
\begin{equation}\label{historymap}
 m_E=\cP_E(R)=\frac{1}{3\mu_e}
   \sum_{\substack{\cS_j,\ i\\ E_i=E\st}} w\prod_{l\ne i}R_{E_l},
                  \qquad 0\le m\le Q,\qquad R=Q-m .
\end{equation}
In any summand the centre sends back a one along \(i\) if the two other incoming bits are zero.

\begin{lemma}\label{zero}
After the shorter history equations have been solved,
\begin{equation}\label{whole}
 Q_E=\frac{1}{3\mu_e}
    \sum_{\substack{\cH_j,\ i\\ E_i=E\st}} w\prod_{l\ne i}Q_{E_l}.
\end{equation}
In particular \(0\le\cP(R)\le Q\) for \(0\le R\le Q\).
\end{lemma}

\begin{proof}
At length zero the sum just counts the mass at the opposite port. To pass to the next length fix the newest input from the parent on port \(i\) and sum over the four possible new incoming bit pairs on the other two ports. The outgoing triple is uniquely determined for each such pair. The factors on those two ports in~\eqref{whole} are now \(R_{E_l}\) or \(m_{E_l}\) by~\eqref{extend}. Although each outgoing bit may depend on the input on the other port, the newest outgoing bits do not affect these factors. The sum of the four products is
\[
                         \prod_{l\ne i}(R_{E_l}+m_{E_l}) .
\]
The part sending a one to the parent is given at time zero by~\eqref{map}, including the pins to one. At each subsequent time it is given by~\eqref{historymap}. Subtracting gives the part sending zero. These are precisely the two extensions in~\eqref{extend}, proving~\eqref{whole} by induction. Restrict its sum to free centres and decrease the factors to obtain the final assertion.
\end{proof}

\subsection{Attainable histories}

Call \(E\) attainable when \(Q_EQ_{E\st}>0\). Suppose \(E\) is attainable and a term in~\eqref{whole} has positive weight. Then \(Q_{E_i}=Q_{E\st}>0\) and the other two \(Q\)'s are positive. Using the same term with any other port in place of \(i\) shows that its reverse mass is also positive. Thus all three histories are attainable. Any remaining term has a zero factor throughout the allowed box \(0\le R\le Q\). This handles, in particular, the possibility \(Q_E>0=Q_{E\st}\). In this case the formal \(m_E\) can even be positive. The short example in Section~\ref{short} has four such coordinates among 48 at the third round. Their edge contributions vanish since \(m_{E\st}=0\). In any positive-weight star term containing \(E\), the product over the other two ports vanishes by~\eqref{whole} applied to \(E\st\).

\begin{lemma}\label{chron}
Suppose each of the two systems~\eqref{historymap} has a solution in the indicated box with
\begin{equation}\label{chronstable}
                       \cP'(R)v<v,\qquad v>0 .
\end{equation}
Both rounds can then be realized as in Lemma~\ref{stable}. At time \(j=1,2\) the port mass is \(\mu_eQ_EQ_{E\st}\) and the mass for a specified initial star, action and array is
\begin{equation}\label{real}
                              w\prod_{l=1}^3 Q_{E_l}.
\end{equation}
At an attainable port the incoming probability is \(m_E/Q_E\).
\end{lemma}

\begin{proof}
The first extension follows from Lemma~\ref{lift}. For~\eqref{real} we use a representative of the old star with specified arms. Equivalently, conditional on its unlabelled type we first assign its arms to the neighbours uniformly and then record their responses in that order. This accounts for all permutations without overcounting.

Suppose the two mass formulas hold at length \(j\). In the conditional equation~\eqref{map} at an attainable \(E\), insert~\eqref{real} at occurrences of \(E\st\). The factor \(Q_{E\st}\) cancels that factor in the new marginal. At the two other ports multiplication by \(1-m_{E_l}/Q_{E_l}\) changes each \(Q_{E_l}\) to \(R_{E_l}\). By the preceding observation all required divisions are legitimate. We obtain the incoming probability \(\cP_E(R)/Q_E=m_E/Q_E\).

On these coordinates let \(D_Q\) be diagonal with entries \(Q_E\). The absolute Jacobian of the conditional equation is
\[
                 D_Q^{-1}\,[\cP'(R)]_{\rm att}\,D_Q ,
\]
where the middle matrix is the principal submatrix on attainable histories. Terms with a zero-mass child vanish identically on this restriction. By nonnegativity,~\eqref{chronstable} gives~\eqref{rho} with the vector \(D_Q^{-1}v_{\rm att}\). Lemmas~\ref{stable} and~\ref{lift} apply. Each factor \(Q_E\) is multiplied by \(m_E/Q_E\) or \(1-m_E/Q_E\), giving exactly~\eqref{extend} at the next length. Histories already of zero joint mass remain so.
\end{proof}

\subsection{The output density}

For the last round use length \(j=2\). Define a polynomial and an edge contribution by
\begin{equation}\label{score}
 Z(r)=\sum_{\cS_2} w\prod_{l=1}^3 r_{E_l},\qquad
 G(m)=\frac32\sum_E\mu_e m_E m_{E\st}.
\end{equation}
The first part of Lemma~\ref{choice} contributes \(Z(R)\) by~\eqref{real}. At each attainable port, conditional on the old history, the two current bits are independent by separation of the two halves. Multiplication by the port mass gives \(\mu_e m_E m_{E\st}\) for the event of a pair with that history. This expression also vanishes on unattainable histories. There are three ports per vertex and each pair contributes one endpoint, with equal contributions in expectation at its two ends by edge reversal as in Lemma~\ref{choice}. Hence the density is exactly
\begin{equation}\label{density}
                              s=Z(R)+G(m).
\end{equation}

There is also a way to count using only edges. Let \(u\) be the probability that a uniformly oriented edge carries a one in its chosen direction and \(v\) the probability that it is a pair. A free vertex with no incoming one sends three ones. A free vertex with one incoming one sends exactly one, necessarily back to the sender, and all other vertices send none. The probability of being paired is \(3v\), so \(3u=3Z(R)+3v\). Substituting into~\eqref{density} gives
\begin{equation}\label{edgeonly}
           s=u+\frac v2
            =\sum_E\mu_e m_E\left(Q_{E\st}+\frac12 m_{E\st}\right).
\end{equation}
The formula for \(u\) follows by multiplying \(m_E/Q_E\) by the port mass on attainable histories. Both products vanish on every unattainable history. This provides a check on the density that requires no summation over stars once the intervals for the edge variables have been verified.
\section{Certification of the message calculation}\label{certificate}

We give the finite inequalities establishing all the required fixed points and the output density. Here and below a bar or underline is a certified bound. The initial star and port masses are rational by~\eqref{params}. Later masses may be irrational.

\subsection{The tables}

For each of the twelve maps~\eqref{map} we check a box \([\underline p,\overline p]\subset[0,1]^{\cE}\) and \(v>0\) such that
\begin{equation}\label{check1}
 \underline p\le P(\overline p),\qquad
 P(\underline p)\le\overline p,\qquad
                        J(\underline p)v<v .
\end{equation}
The map preserves the box. Throughout it \(0\le J(p)\le J(\underline p)\) entrywise. In the norm \(\|x\|_v=\max_e |x_e|/v_e\) the last test gives a strict contraction. We specify the solution by this box. Uniqueness is only needed within it. In particular this gives~\eqref{rho} at the solution. Together with Lemma~\ref{lift} this justifies successively enclosing the next masses by~\eqref{multiply} and~\eqref{starprod}.

The stored types include each port of a listed star and all their reversals. If neither orientation occurs in a listed star, the bits are zero, and this type does not enter any other equation. We can supply a positive weight of one on each such coordinate. No later listed star descends from an omitted one.

Here are the sizes of the twelve tables, with both orientations of a port counted when distinct. No normalization of the retained star masses is made. The column \(\theta\) bounds the maximum of the component ratios \( (J(\underline p)v)_e/v_e\) from above, using interval bounds on the coefficients. We round these upper bounds upwards to six places for the reference witness specified in Section~\ref{reproduce}.
\begin{center}
\begin{tabular}{@{}rrrr@{\qquad}rrrr@{}}
\toprule
Round&Stars&Ports&\(\theta\)&Round&Stars&Ports&\(\theta\)\\
\midrule
1&5&3 &0.999958&7&429\,742&8\,676&0.999987\\
2&28&12 &0.999995&8&1\,315\,464&28\,410&0.999988\\
3&281&48 &0.999981&9&3\,331\,727&89\,658&0.999989\\
4&2\,342&178 &0.999979&10&5\,643\,324&328\,100&0.999994\\
5&13\,585&644 &0.999984&11&12\,783\,338&850\,220&0.999996\\
6&87\,842&2\,398 &0.999985&12&17\,694\,333&1\,745\,559&0.999996\\
\bottomrule
\end{tabular}
\end{center}
High density was the objective in choosing the rule. The test only requires strict contraction, so a rule can be retained even with a very small margin. The first three maps are genuinely close to instability. At the specified solutions the spectral radii of \(J(p)\) round to \(0.999942,0.999986,0.999929\), respectively. To certify this, let \(A^-,A^+\) enclose \(J(p)\) entrywise and \(l,h\) be the ends of the proposed rounding interval. The program \file{spectrum.py} exhibits \(v>0\) with \(A^+v<hv\), and a nonzero \(u\ge0\) with \((A^-u)_i>lu_i\) whenever \(u_i>0\). Iteration using the least ratio on this support proves the strict lower bound. The upper bound follows from the weighted norm. These checks use just the first three tables.

\subsection{The two deterministic rounds}

Suppose \(\ell\le Q\le h\) are the enclosures supplied by~\eqref{extend}. We use vectors \(a,b\) satisfying \(0\le a\le b\le h\) and \(a\le\ell\). For each fixed true \(Q\), the nonempty box to be preserved is
\[
                        a\le m\le\min(b,Q).
\]
Throughout the box,
\[
       L=(\ell-b)_+\le Q-m\le H=h-a .
\]
Use lower and upper coefficients \(\cP^-,\cP^+\) in~\eqref{historymap} by taking respectively the lower or upper star masses and the opposite bound on the denominator. The checks are
\begin{equation}\label{check2}
 \cP^-(L)\ge a,\qquad
 \cP_E^+(H)\le b_E\ \text{if } b_E<h_E,\qquad
                          (\cP^+)'(H)v<v,\quad v>0 .
\end{equation}
The map \(m\mapsto\cP(Q-m)\) takes values at most \(Q\) by Lemma~\ref{zero}, including when \(b_E=h_E\). Thus the first two checks give the required inclusion. Nonnegative coefficients give the derivative bound on the whole box. Contraction proves the fixed point and~\eqref{chronstable}. Again we use the solution in the certified box. This argument works even for a coordinate where \(Q_E=0\).

There are \(4^j\) formal histories per old port at time \(j\). To evaluate~\eqref{historymap}, for each occurrence of an old port and each positive initial action weight, enumerate the \(8^j\) labelled arrays and keep the ones ending free. The two rounds use respectively \(6\,982\,236\) and \(27\,928\,944\) coordinates. The numbers of terms in the corresponding vertex polynomials, counted before combining like terms, are \(83\,555\,148\) and \(567\,539\,520\). The three choices of distinguished port give the marginal equations. The analogous upper bounds on the component ratios in~\eqref{check2} are \(0.999913\) and \(0.999965\). These ratios bound the contraction on the full formal box. They need not equal the spectral radii at its fixed point.

\subsection{A lower bound using the cancellation of first-order errors}

Let \(Z^\pm,G^\pm\) use the upper and lower masses in~\eqref{score}. Direct interval evaluation gives
\begin{equation}\label{direct}
         Z^-(L)+G^-(a)\le s\le Z^+(H)+G^+(b).
\end{equation}
The lower endpoint of the direct interval exceeds \(897959/(2\cdot10^6)\) and its upper endpoint is below \(897961/(2\cdot10^6)\). Its lower endpoint falls short of \(22/49\). We obtain a simple rational bound by retaining a cancellation between the two summands of~\eqref{density}.

For each history put \(U_E=\partial_E Z^+(H)\). Write \(\Delta_w\) for the sum of the widths of the coefficient intervals of \(Z\), counting summands with multiplicity. Then
\begin{align}
 s&\ge Z^+(H)-\Delta_w+G^-(a)-B,\label{sharper}\\
 B&=\sum_E\left[
   (U_E-3\underline\mu_e a_{E\st})(b_E-a_E)
                  +U_E(h_E-\ell_E)\right].\notag
\end{align}
To see this, differentiation at the true response gives
\begin{equation}\label{gradient}
                  \partial_E Z(R)=3\mu_e m_{E\st}
\end{equation}
by~\eqref{historymap}, counting each occurrence of \(E\). In particular \(U_E\ge3\underline\mu_e a_{E\st}\). Put \(d=m-a\), \(e'=h-Q\), both nonnegative. Then \(H-R=d+e'\). All partial derivatives of \(Z\) are increasing in each coordinate on the nonnegative orthant. Integration on the segment from \(R\) to \(H\), followed by \(H\le\1\), gives
\[
         Z(R)\ge Z(H)-U\cdot(d+e')
            \ge Z^+(H)-\Delta_w-U\cdot(d+e').
\]
By reversal symmetry of the lower edge masses,
\[
         G(m)\ge G^-(a)+3\sum_E\underline\mu_e a_{E\st} d_E .
\]
Adding and using \(d\le b-a\), \(e'\le h-\ell\) proves~\eqref{sharper}. No independence between the errors is needed. Identity~\eqref{gradient} explains the cancellation of the first-order error in \(m\) at fixed \(Q\).

\begin{proposition}[Finite computation]\label{computed}
For the data in Section~\ref{reproduce}, all twelve tests~\eqref{check1} and both tests~\eqref{check2} hold. The direct lower bound in~\eqref{direct} exceeds \(448979/10^6\) and the upper bound is less than \(897961/(2\cdot10^6)\). The right side of~\eqref{sharper} is greater than \(22/49\).
\end{proposition}

\begin{proof}[Verification]
The program \file{verify.cpp} uses the integer inequalities described in Section~\ref{reproduce}. It checks the mass enclosures, every row of~\eqref{check1} and~\eqref{check2}, and the final numerator comparisons. In particular it uses the full set of histories in~\eqref{check2}. The positive test vectors are only witnesses. The procedure that searches for them is not required for checking them.
\end{proof}

\begin{proof}[Proof of Theorem~\ref{main} given Proposition~\ref{input}]
Apply Lemmas~\ref{stable}, \ref{lift} and~\ref{chron} using Proposition~\ref{computed} and then use Lemma~\ref{choice}. All operations preserve the factor property. Equations~\eqref{density}--\eqref{sharper} and Proposition~\ref{computed} give the asserted density.

For a binary factor, the conditional probability of occupation given the labels in the radius-\(r\) ball about the vertex converges in \(L^1\) to the occupation indicator. Take a version symmetric under all automorphisms of the finite rooted ball by averaging and threshold it at \(1/2\). If its error probability is \(\delta_r\), delete both endpoints of any selected edge. Whenever the four threshold decisions on a star are all correct, its centre is unchanged from the factor. The resulting block factor of radius \(r+1\) therefore has density at least \(s-4\delta_r\), with \(\delta_r\to0\).
\end{proof}

\subsection{A short example requiring no decision files}\label{short}

The same proof yields a smaller example that can be checked with a few lines of input parameters. Start with~\eqref{params}. All vertices are free in round one, except that a vacant vertex with three occupied neighbours is free with probability \(1/8\) and pinned to zero otherwise. In every subsequent round a vertex is free precisely when at most one incoming bit was one in the preceding round. All others are pinned to zero. There are no permanent omissions. Apply Lemma~\ref{choice} after the last round.

\begin{proposition}\label{small}
For this rule the three-round density is greater than \(0.446473\), and the five-round density is greater than \(0.447075\). In both versions, given the starting decoration and the first-round coins, almost surely each message can be determined from finite data without prescribing bits at the boundary.
\end{proposition}
\begin{proof}
Use the initial stars as the base of Section~\ref{fourteen}, with the first round at time zero. Equations~\eqref{extend}--\eqref{density} and their proofs apply unchanged to any fixed number of repetitions. The initial weights of the occupied-centre star, the three vacant-centre stars with at most two occupied neighbours, and the two actions on the final star, in that order with the free action first, are
\[
  \frac{1}{34800000}\left(14800000,\ 348504,\ 2439528,\ 9675432,\ 942067,\ 6594469\right).
\]
The checks~\eqref{check2} and~\eqref{direct} with these inputs, including the first round with \(Q=\1\), are implemented in \file{example.py}. Here are the counts and the densities rounded to six places.
\begin{center}
\begin{tabular}{@{}rrrrr@{}}
\toprule
Round&Histories&Free terms&Extreme iterations&Density\\
\midrule
1&3&5&3500&0.443485\\
2&12&24&20000&0.445951\\
3&48&192&3200&0.446473\\
4&192&1536&2100&0.446820\\
5&768&12288&1400&0.447075\\
\bottomrule
\end{tabular}
\end{center}
In rounds three and five the excess over the respective displayed decimal is strictly between \(2\cdot10^{-7}\) and \(4\cdot10^{-7}\). These comparisons use the unrounded rational bounds.

For an additional support check in \file{example.py}, write the system for both \(m\) and \(R\) using only sums and products of nonnegative terms. At a free centre the weight for sending zero involves \(m_jm_k+m_jR_k+R_jm_k\), with \(j,k\) denoting the other histories. At a pinned centre it involves \(Q_jQ_k\). These identities follow by subtraction in~\eqref{whole}. Positivity therefore satisfies a Boolean system with disjunction for sums and conjunction for products. Iterate from all true for an upper bound and propagate the positive lower endpoints of \(m,R\) for a lower bound, retaining each proved positive. The two supports coincide. The counts with \(Q_EQ_{E\st}>0\) are \(3,12,36,118,412\), and at the third round exactly four coordinates have \(m_E>0=Q_{E\st}\).
To check the last assertion, \file{extremes.cpp} instead distinguishes the parent and both children from the outset. At each round start at \(a=0,b=h\). Iterate the two assignments simultaneously,
\[
       a\gets\min\{\ell,\cP((\ell-b)_+)\},\qquad
       b\gets\min\{h,\cP(h-a)\},
\]
rounding the lower end down and the upper end up on the grid of step \(2^{-192}\). All star weights are exact here. The intervals are nested by order reversal. After the respective numbers of iterations in the table the program checks~\eqref{check2} and~\eqref{direct}. It counts ordered child assignments, so the numbers of terms differ from the unlabelled star counts above.

Indeed, with the preceding rounds fixed as decorations, the two extreme boundary assignments bracket every depth-\(r\) bit. Their roles as lower and upper assignments alternate with \(r\). On attainable types multiply the two conditional success probabilities by the true prefix mass. Their recursion is the same order-reversing map as in~\eqref{historymap}, exchanging the two bounds at each step. This follows by the same cancellation as in Lemma~\ref{chron}, using independent branches for each of the two assignments separately. Hence the computed intervals enclose both extremes. For the upper iteration one may include unattainable coordinates, since terms involving an impossible child vanish on the true domain and all coefficients are nonnegative.

Once the box test holds, the difference between the two extremal probabilities decays geometrically in the weighted norm on attainable types. The extremal bits at a given depth are ordered, so their probability of disagreement is exactly this difference after undoing the prefix scaling. By nesting of feasible bit ranges the two bits eventually agree almost surely. Iterating over finitely many rounds proves finite determination relative to the starting decoration. No bound on the coding radius of that starting decoration is used.
\end{proof}

\section{A criterion for the starting process}\label{criterion}

We now prove Proposition~\ref{input}. The tree process will first be sampled in distribution, with independent noise added to its spins. Our aim is to recover the spins from a new family of independent noises, the innovations. This follows the Brownian observation approach of Nam, Sly and Zhang~\cite{NSZ}. See also~\cite{Ising} for the sharp threshold in the free Ising model. Here we need estimates for a process with three edge states and a forbidden spin pair. We obtain them from a contraction averaged over the observations in a side branch.

\subsection{Likelihoods on a half-tree}

A site observation is a signal generated from the spin at that site with private randomness. Its channel may vary by site. Given all spins, random inputs at different sites are independent. The signals may include an exact spin, a path of a Brownian motion with that spin as drift, or the constant signal. All spaces of observations below are standard Borel.

Consider a half-tree entered along a directed edge, including the vertex reached but excluding its predecessor. Let \(\nu_i\) be the conditional law of the observations in this half-tree given the entering edge state \(i\). Use \(\nu=\sum_i\pi_i\nu_i\) as reference, and form the likelihood column
\[
           z=(a,b,c)\tr
            =\left(\frac{\D\nu_A}{\D\nu},\frac{\D\nu_B}{\D\nu},
                         \frac{\D\nu_C}{\D\nu}\right)\tr .
\]
Then \(\pi z=1\) and \(\int z\,\D\nu=\1\). Under \(A\) and \(C\) the reached vertex is vacant. Given the two successor spins its own signal and the entire continuation have the same law for these two entering states. The ratios of their mixing probabilities in~\eqref{children} are
\[
     k_i=\frac{(1-q)w_{i+1}}{q w_i}\quad(0\le i\le2),\qquad
     k_-=\min_i k_i,\qquad k_+=\max_i k_i .
\]
The likelihood belongs almost surely to the compact triangle
\begin{equation}\label{triangle}
         \cD=\{z\ge0:\ \pi z=1,\quad k_-a\le c\le k_+a\}.
\end{equation}
This mixture comparison includes singular observation channels and countably many observations. The vertices are the rays \((1,0,k_-)\tr,(1,0,k_+)\tr,(0,1,0)\tr\) normalized by \(\pi\). We have \(k_-<k_+\), and \(\1\in\cD\) by averaging the likelihood.

Fix an interior vertex of a path. Its one branch off the path has side likelihood \(z\), with the edge directed into that branch. For the edge states along the path the joint kernel of the next state and the side observations relative to \(\nu\) is
\begin{equation}\label{transfer}
 T_z=\begin{pmatrix}
  v_0/(1-q)&v_1/(1-q)&0\\
  0&0&c\\
  v_1/q&v_2/q&0
 \end{pmatrix},\qquad v_i=w_i a+w_{i+1}b .
\end{equation}
Indeed, for a vacant path vertex, sum~\eqref{children} over the spin of its side neighbour, weighting by \(a,b\). At an occupied path vertex both successors are vacant and the side likelihood is \(c\). Integrating gives the path transition matrix \(P_0\). Its third power is strictly positive by the pattern of positive entries in~\eqref{transfer} at \(z=\1\).

If the path vertex itself is revealed, split \(T_z\) into \(T_z^0\), obtained by zeroing the middle row, and \(T_z^1\), keeping only that row. These correspond to the two revealed values with counting measure on the values. The second matrix has rank at most one.

\subsection{A matrix inequality}

For \(T=T_z\) or \(T_z^0\) and \(L\in\cD\), put
\[
 Y=TL,\qquad t=\pi Y,\qquad
 F_T(L)=Y/t,\qquad J_T(L)=\D F_T(L).
\]
For the Jacobian use the two coordinates \((L_A,L_B)\), with \(L_C\) fixed by \(\pi L=1\), and the analogous output coordinates. Each \(v_i\) is bounded above and bounded away from zero because \(a+b\) is, and all \(w_i\) are positive. Similarly \(Y_A,Y_C,t\) have positive uniform lower and finite upper bounds. The ratio \(Y_C/Y_A\) is a weighted average of \(k_0,k_1,k_2\), as is seen by expanding the first and third rows. This last assertion holds for any nonnegative \(L\) with \(L_A+L_B>0\). In particular \(F_T\) maps \(\cD\) into itself and is smooth in a neighbourhood of this triangle.

\begin{proposition}\label{criterionprop}
Suppose \(H,S_A,S_B\) are continuous symmetric \(2\times2\) matrix functions on \(\cD\), with \(H\) positive definite. Write
\[
             \mathcal A_T(L)=t J_T(L)\tr H(F_T(L))J_T(L).
\]
Suppose for all \(L,z\in\cD\) and some \(0<\rho<1/2\),
\begin{align}
 \mathcal A_{T_z}(L)&\preceq
  \rho H(L)+(a-1)S_A(L)+(b-1)S_B(L),                     \label{future}\\
 \mathcal A_{T_z^0}(L)&\preceq
  \rho\big((1-q)a+qb\big)H(L).                            \label{past}
\end{align}
Then the spin process is a factor of IID.
\end{proposition}

Here \(\preceq\) is the order on quadratic forms. We prove the proposition in the next three sections and verify its hypotheses for~\eqref{params} in Section~\ref{bernstein}. In both inequalities the right side integrates to \(\rho H(L)\) under the side reference measure for fixed \(L\). The extra terms in~\eqref{future} allow the bound to depend on the side observation with zero mean correction. Equation~\eqref{past} includes the mass of observing a zero at the path vertex. A revealed one will make the correlation across that vertex vanish.

\section{Correlation across a path}\label{path}

For finite random variables \(U,V\), write \(\mc(U,V)\) for their maximal correlation, the supremum of the absolute correlations of square-integrable functions of the two variables. Give it value zero if either variable is constant. This is the norm of conditional expectation between the two centred \(L^2\) spaces. It is at most one. For a Markov chain, composition bounds the maximal correlation of its ends by the product of the corresponding norms along any subdivision.

Consider consecutive interior vertices of a path, with each either unobserved or exactly revealed, and with arbitrary channels in the side branches. In this section constants may depend on the data in Proposition~\ref{criterionprop}, uniformly in all the channels and path lengths.

\subsection{Iteration under a reference measure}

For \(n\ge1\) such vertices restrict to the event that every revealed spin among them is zero. Let \(T_i\) be \(T_{z_i}\) or \(T_{z_i}^0\) as appropriate, and set
\[
 K=T_1\cdots T_n,\qquad Z_K=\pi K\1,\qquad F_K(L)=KL/(\pi KL).
\]
Write \(\nu_*\) for the product of the \(n\) separate side reference measures. This is generally different from the joint law of the side observations.
\begin{lemma}\label{iterate}
Under~\eqref{future} and~\eqref{past},
\[
          \int Z_K\,\|\D F_K(\1)\|_{\rm Frob}^2\,\D\nu_*
                                      \le C\rho^n .
\]
\end{lemma}
\begin{proof}
Start at the right with \(L=\1\) and a fixed tangent vector. Multiply from right to left, normalizing the likelihood and propagating the vector by the Jacobian at each step. The product of the successive normalizations \(t\) is \(Z_K\). By composition the Jacobian product is \(\D F_K(\1)\).

Under the product reference measure the arriving likelihood and vector depend only on factors to the right of the current one. Conditional on these factors, the expected outgoing quadratic form, weighted by the new \(t\), is at most \(\rho\) times the arriving form, by the integrated inequalities. Iterate with all previous weights included. Sum over the two unit coordinate vectors and use the uniform bounds above and away from zero for the eigenvalues of \(H\).
\end{proof}

\subsection{A bound uniform over exterior observations}

A run of \(m\) interior path vertices has two boundary edge states, entering the first vertex and leaving the last one. The run kernel is the product of the \(m\) transfer matrices, allowing either revealed value.
\begin{lemma}\label{boundary}
There is a variable \(0\le\tau\le1\) determined by the run observations, including its side branches, with the following properties.
\begin{enumerate}
\item Every probability table obtained by nonnegative row and column scaling of the run kernel and normalization has maximal correlation at most \(\tau\).
\item For every possible pair of boundary states \(i,j\),
\[
                 \EE[\tau^2\mid i,j]\le C\rho^m .
\]
This expectation is under the original spin and observation law conditional on the boundary states.
\end{enumerate}
\end{lemma}

\begin{proof}
For \(m<3\) take \(\tau=1\) and increase \(C\). In longer runs a revealed one gives rank at most one, so take \(\tau=0\) there. Otherwise write the kernel as
\[
             M=T_1KT_m,\qquad K=T_2\cdots T_{m-1},\qquad Z_K=\pi K\1.
\]
We first show that the entries of \(K/Z_K\) are uniformly bounded above, with a uniform positive lower bound on
\begin{equation}\label{block}
                           \{A,C\}\times\{A,B\}.
\end{equation}
The comparison constants for~\eqref{block} depend only on \(q,w_0,\ldots,w_3\). The upper bound follows from positivity of \(\pi\). Let \(R_0\) interchange \(B,C\), and set \(D_\pi=\diag(\pi)\). Directly from~\eqref{transfer},
\[
              D_\pi T=R_0 T\tr D_\pi R_0
\]
for \(T_z\) and for \(T_z^0\). Indeed, removing the \(B,C\) entry on the left removes precisely its own image under transposition and reversal. If \(K^{\rm rev}\) is the same product in reverse order, it follows that \(\pi K^{\rm rev}\1=Z_K\) and
\[
             \pi K e_A=\pi_A(K^{\rm rev}\1)_A\ge c_0 Z_K,
\]
where \(e_A\) is the first coordinate vector. The last inequality uses the uniform lower bound on the \(A\) coordinate of the normalized output of a nonempty product on \(\1\).

Apply \(K\) to \(e_A\) starting from the right. After the first multiplication the normalized column is in \(\cD\) by the ratio comparison following~\eqref{transfer}. Its \(A,C\) entries are bounded away from zero, and this holds after all further normalized steps. Hence \(K_{AA},K_{CA}\ge c_1 Z_K\). The first two columns of the rightmost factor are entrywise comparable, including the common zero at \(B\). Left multiplication by nonnegative matrices preserves this comparison. This proves~\eqref{block}.

Replace entry \((B,C)\) by one in \(T_1,T_m\), obtaining \(U,V\) respectively. The original entries can be taken out as a multiplier on row \(B\) of \(U\) and column \(C\) of \(V\), even if they vanish. Thus \(M\) is a nonnegative scaling of \(Q_0=U(K/Z_K)V\). Every row of \(U\) has a uniformly positive entry in column \(A\) or \(C\) and every column of \(V\) has one in row \(A\) or \(B\). By~\eqref{block}, all entries of \(Q_0\) lie between two uniform positive constants.

Now put \(y=K\1/Z_K\), \(l=\pi K/Z_K\), and write
\[
              K/Z_K=yl+E,\qquad E\1=0,\quad\pi E=0 .
\]
On the tangent plane \(\pi h=0\), \(Eh\) is \(\D F_K(\1)h\) in ambient coordinates. Projecting an arbitrary \(h\) to \(h-(\pi h)\1\) therefore gives
\[
                     \|E\|\le C\|\D F_K(\1)\|_{\rm Frob}=C\eta .
\]
The bounded rank-one term \((Uy)(lV)\) in \(Q_0\) has zero two-by-two minors. Subtracting these minors from those of \(Q_0\) shows that the latter have absolute value at most \(C\eta\). Write \(Q_{ij}\) for the entries of \(Q_0\). For any row and column multipliers \(r_i,s_j\ge0\) giving a probability table \(p\) after normalization, on positive marginals
\[
 \left|\frac{p_{ij}}{p_{i+}p_{+j}}-1\right|
   =\left|\frac{\sum_{k,l}r_k s_l(Q_{ij}Q_{kl}-Q_{il}Q_{kj})}
                 {\sum_{k,l}r_k s_l Q_{il}Q_{kj}}\right|\le C\eta .
\]
Integrating against products of centred functions with unit variance under the product of the marginals gives the required bound with \(\tau=\min(1,C\eta)\).

It remains to change measures. The internal vertices and their side trees are independent of the exterior given the two boundary states. This follows by cutting~\eqref{factorization} at both edges on finite cylinders, then including the private site noises. Conditional on boundary states \(i,j\), the joint density of the side observations together with the event of no revealed one in the run, relative to the product of all \(m\) side reference measures, is
\begin{equation}\label{bridge}
                               \frac{M_{ij}}{(P_0^m)_{ij}} .
\end{equation}
Indeed, summing over the interior edge states yields the numerator. The denominator is the transition probability from \(i\) to \(j\) after integrating out the observations, including summing over all possible revelations. By positivity of \(P_0^3\) it is bounded below for \(m\ge3\). The numerator is at most \(CZ_K\). The first and last side reference measures have mass one and do not enter \(K\). Lemma~\ref{iterate} now bounds the conditional second moment by \(C\rho^{m-2}\), and increasing the constant finishes the proof.
\end{proof}

\section{Random batches and closed walks}\label{walks}

Give every vertex an independent uniform mark in \(\{1,\ldots,B\}\), independent of the spins. Reveal the spins in increasing order of their marks. Fix a batch \(b\). Vertices with smaller, equal and larger marks are called previous, active and future, respectively. All marks are known. Previous spins are known exactly, future vertices have no direct observation, and active vertices have site channels. The choice of channel on being active at a given location will be deterministic.

For fixed marks the posterior edge states along any finite path form a possibly inhomogeneous Markov chain. Indeed the weights factor along the path by~\eqref{factorization} and~\eqref{transfer}. A direct observation at a path vertex multiplies the rows by likelihoods depending on its spin. The components outside the two ends of the path supply factors depending only on the two end states separately. This derivation uses only finitely many conditional kernels, even for infinite sets of side observations. In particular any subpath has a posterior table on its two boundary states obtained by row and column scaling of its kernel.

By a segment we mean a simple path of positive length, including its two endpoints. Its side branches in this argument are the components reached through the off-path edges at its internal vertices.

\begin{lemma}\label{segment}
For \(B\) sufficiently large there are \(C_1<\infty\), \(\rho_1<1/2\) with the following property. For each segment \(I\) of \(l\ge1\) edges we can bound the posterior maximal correlation between its first and last edge states by a variable \(\tau_I\in[0,1]\) using only the internal vertices and their side branches. With both labelled end stars and their central marks fixed,
\begin{equation}\label{second}
                           \EE[\tau_I^2\mid\text{end data}]
                                      \le C_1\rho_1^l .
\end{equation}
This holds uniformly over batches and choices of active site channels.
\end{lemma}

\begin{figure}[htbp]
\centering
\begin{tikzpicture}[x=1.28cm,y=1cm]
\draw (-.27,.45)--(0,0)--(-.27,-.45) (9.27,.45)--(9,0)--(9.27,-.45) (0,0)--(9,0);
\foreach \i in {1,...,8}{
  \draw (\i,0)--(\i,.53);
  \draw[fill=white] (\i,.53) circle (1.6pt);
}
\foreach \i in {0,...,9}{
  \draw[fill=white,thick] (\i,0) circle (3.3pt);
  \node[font=\small] at (\i,-.41) {\(v_{\i}\)};
}
\foreach \i in {0,9}{\fill[ink] (\i,0) circle (3.4pt);}
\draw[ink,fill=ink!25,thick] (3.90,-.13) rectangle (4.10,.13);
\foreach \i in {.5,3.5,4.5,8.5}{\draw[ink,dashed] (\i,-.23)--(\i,.86);}
\draw[ink,line width=.9pt] (.74,.86)--(3.26,.86) (4.74,.86)--(8.26,.86);
\node[ink,font=\small] at (2,1.18) {run of three};
\node[ink,font=\small] at (6.5,1.18) {run of four};
\node[ink,font=\small] at (4,.92) {active};
\end{tikzpicture}
\caption{A segment with one active interior vertex. The end stars specify the spins of \(v_1,v_8\) but leave their batch marks random. Fixing the states of the four edges crossed by dashed lines separates the runs, each with its own side branches.}\label{figruns}
\end{figure}
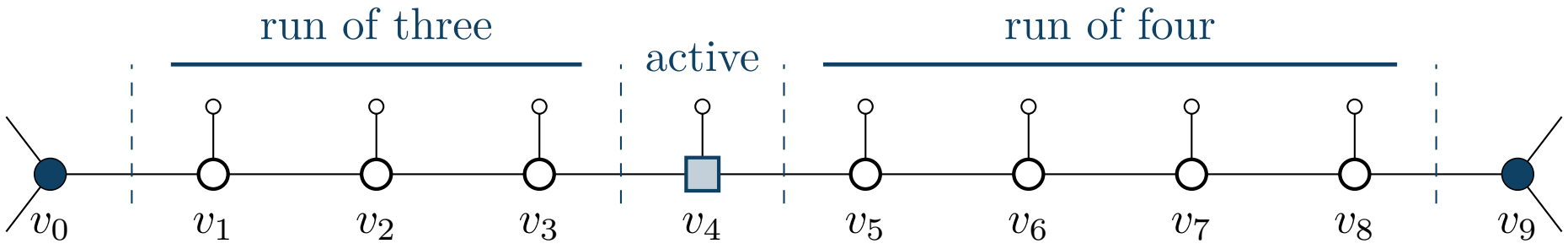

\begin{proof}
Fix the marks. Remove the active sites from the list of \(m=l-1\) interior vertices and split it into consecutive runs of the others, as in Figure~\ref{figruns}. Multiply the \(\tau\)'s of Lemma~\ref{boundary} for these runs to form \(\tau_I\), taking an empty product to be one. At each active site use the bound one. Composition in the posterior chain proves the asserted bound on maximal correlation.

To estimate its expectation, return to the original law of the spins and signals. Given the end stars, the boundary edge states of the whole segment are fixed. Condition further on the boundary states of every run. The runs together with their side components are then independent by cutting the product in~\eqref{factorization} at those edges. We have imposed no conditions on the interior observation outcomes. If there are \(a\) active interior vertices there are at most \(a+1\) runs, containing \(m-a\) vertices in total. Lemma~\ref{boundary} therefore bounds the conditional second moment by \(C^{a+1}\rho^{m-a}\), with \(C\ge1\). This estimate is uniform over the additional boundary states and marks.

Average over the independent internal marks. The bound becomes
\[
                 C\left((1-1/B)\rho+C/B\right)^m .
\]
Choose \(B\) so large that the bracket is some \(\rho_1<1/2\) and adjust the constant for \(l=m+1\).
\end{proof}

We will use several observation schedules in a batch. Each specifies a deterministic channel for each active site. The complete collections of local noises, one collection per site, are independent across sites and independent of the spins and marks. Schedules may use the same noise at any given site, for instance the same Brownian path observed to different deterministic times. Write \(\Gamma^{(i)}_{uv}\) for the posterior covariance of \(X_u,X_v\) given all observations and marks in schedule \(i\). Each covariance conditions on its own schedule only.

\begin{lemma}\label{walk}
Fix \(\gamma>1\) with \(2\gamma\rho_1<1\). There is \(K<\infty\) such that, for every \(j\ge2\) and any \(j\) schedules as above, with \(z_0=z_j=o\),
\begin{equation}\label{walksum}
 \sum_{z_1,\ldots,z_{j-1}}\gamma^{N}
     \EE\prod_{i=1}^j|\Gamma^{(i)}_{z_{i-1}z_i}|\le K^j j! .
\end{equation}
Here \(N\) is the number of edges in the smallest subtree containing the \(z_i\). The expectation includes the random marks.
\end{lemma}

\begin{proof}
For a fixed tuple let \(S\) be the union of the geodesics joining consecutive visits, a finite subtree. Retain all distinct visited vertices and all vertices of degree three in \(S\). Join two retained vertices in the reduced tree precisely when the open path between them in \(S\) contains no retained vertex. Each such edge represents the full segment between its endpoints. Its internal vertices have degree two in \(S\), so their side branches miss \(S\) completely. Each leaf of \(S\) is visited. If \(N>0\), there are at most \(j\) distinct visits and at most \(j-2\) branching vertices, hence fewer than \(2j\) retained vertices. The case \(N=0\) contributes at most one.

Each geodesic between consecutive visits traverses whole segments. The endpoint spins are functions of the corresponding edge states. Use Lemma~\ref{segment} and composition, bounding standard deviations and transitions at retained vertices by one. This bounds the absolute covariance for a step by the product of \(\tau_I\)'s for that schedule along the geodesic. Every segment is used at least twice, as it separates two sets of visited vertices and the walk closes. Keep just its first two occurrences, increasing the bound.

Condition on the labelled spin stars at all retained vertices and on the marks of the retained vertices themselves. In particular the marks of internal neighbours of those vertices are still random. The data used in different segments consist of their interiors and the attached side components, which are disjoint. To see conditional independence, first truncate all side branches. In~\eqref{factorization}, every factor at a retained centre is now fixed, as are all denominators for edges incident with it. All remaining factors group by component after removing the retained centres. Each segment interior lies in its own component, since all branching vertices were retained. This proves the assertion for spins, also in the limit by cylinder events. The marks off the retained set and the site noise collections are independent across sites and of the spins. The law for each segment is the one in Lemma~\ref{segment} with its boundary states fixed. The two retained occurrences \(\tau_I^{(i)},\tau_I^{(k)}\) within a segment may depend on the very same observations. Conditional Cauchy--Schwarz and~\eqref{second} give
\[
     \EE[\tau_I^{(i)}\tau_I^{(k)}\mid\text{retained data}]
                                    \le C_1\rho_1^{|I|},
\]
where \(|I|\) counts edges. With \(a\) segments the bound for the tuple is \(C_1^a\rho_1^N\).

Root an ordered version of the reduced tree at \(o\). There are at most \(C^j\) such shapes by encoding each traversal with one outward and one return step per edge. The ordered visits, with repetitions, can be specified in at most \((2j)^j\le(2\mathrm e)^j j!\) ways. Each segment of length \(l\) has at most \(3\cdot2^{l-1}\) nonbacktracking embeddings starting at its parent end, even allowing collisions with the other segments. Every actual tuple has at least one such description. Allowing extra orders and inconsistent embeddings only increases the count. Thus the sum per segment is bounded by
\[
                    C_1\sum_{l\ge1}3\cdot2^{l-1}(\gamma\rho_1)^l<\infty .
\]
Absorbing all exponential factors into \(K\) proves~\eqref{walksum}.
\end{proof}

\section{Recovering the spins from innovations}\label{innovations}

We give the analytic step of Proposition~\ref{criterionprop} in detail. It is necessary to recover the spin field from independent input. Merely exhibiting independent noise as a function of observations would prove the opposite measurability statement.

\subsection{The observation process}

On the probability space of the spins and marks, let \(B_v\) be independent standard Brownian motions independent of all spins and marks, and put
\[
                        Y_v(t)=tX_v+B_v(t).
\]
In each batch start its active observations at time zero. Initially the entire mark field and all earlier batch observation paths are known. Each earlier path reveals its spin by \(Y_v(n)/n\to X_v\) almost surely, and then its Brownian motion. These earlier Brownian motions are independent of all spins given the marks. Thus for posterior spin calculations the initial information is equivalent to the marks and the previously revealed spins.

Write \(\cF_t\) for the initial information together with all active observations up to time \(t\), completed. For active sites let
\begin{equation}\label{innovation}
  m_v(t)=\EE[X_v\mid\cF_t],\qquad
  W_v(t)=Y_v(t)-\int_0^t m_v(r)\,\D r .
\end{equation}
Bounded progressive versions of the means can be obtained by taking the limsup of the conditional means using observations and earlier spins restricted to increasing balls about \(v\), with the marks known. In a finite ball the posterior is given by continuous Gaussian likelihoods for each possible initial observation of positive probability. Martingale convergence gives a version at every fixed time, which also suffices for the time integral by Fubini. Use a fixed default on finite data of zero probability. With the ball centred at the site being estimated, this prescription commutes with every tree automorphism simultaneously.

Conditionally on the marks, each finite vector of the \(W_v\)'s is a continuous martingale. Given \(\cF_s\) both the observation increment and the drift integral over \([s,t]\) have conditional expectation \((t-s)m_v(s)\), by independent future noise and the tower property. Quadratic covariations are \(tI\) since the corrections have finite variation. By Lévy's characterization~\cite[Chapter~3]{KS} these are independent standard Brownian motions with increments independent of the past filtration. This holds for every finite subfamily conditionally on the marks, which fix the index set. Successive batches therefore produce an IID family of innovations independent of the marks. For clarity, if \(W\) denotes one such vector, Itô's formula makes \(\exp(i\lambda\cdot W(t)+|\lambda|^2t/2)\) a local martingale bounded on each finite time interval. Conditioning at \(s<t\) gives the characteristic function \(\exp(-|\lambda|^2(t-s)/2)\) for \(W(t)-W(s)\) given \(\cF_s\). One may first pass to the right-continuous filtration, since the continuous square-integrable martingales remain martingales by reverse martingale convergence. A monotone class argument on finite sets of sites and rational times gives independence of all new paths from the previous batches, conditionally on the marks.

\subsection{Restart on a finite set}

Fix \(s\ge0\), \(h>0\). Retain \(\cF_s\) in its entirety but continue observing only the active set \(U\) in a deterministic finite ball about \(o\). Write
\[
 Z_v(r)=Y_v(s+r)-Y_v(s),\qquad
 \cF^U_r=\cF_s\vee\sigma\{Z_v(t):v\in U,\ 0\le t\le r\},
                       \quad 0\le r\le h .
\]
When \(o\) is inactive take the target \(Z_o(h)\) and its derivatives to be zero. Conditional on the marks, the law \(\nu_U\) of \(X_U\) given \(\cF_s\) serves as a random prior. Define
\[
 \Phi_U(r,z)=\log\sum_{\eta\in\{0,1\}^U}\nu_U(\eta)
                         \exp\big(\eta\cdot z-r|\eta|^2/2\big).
\]
Conditional on \(X_U=\eta\) and this past, the future Brownian increments on \(U\) are independent. Relative to zero drift the likelihood of their observations is \(\exp(\eta\cdot Z_U(r)-r|\eta|^2/2)\). This follows by multiplying the normal increment densities on finite time grids, then taking an increasing sequence with dense union. The likelihood depends only on the final increment. The prior can have arbitrary dependence among its coordinates. Differentiating the finite sum gives
\[
       m^U(r)=\nabla_z\Phi_U(r,Z_U(r)),\qquad
       C^U(r)=\nabla_z^2\Phi_U(r,Z_U(r))
\]
as the conditional mean and covariance of \(X_U\) given \(\cF^U_r\). In particular \(C^U(r)\) is a submatrix of the full posterior covariance with active observations up to time \(s+r\) in the ball and \(s\) outside. These are schedules as in Lemma~\ref{walk}. The ball is deterministic, even though its active subset is random. The posterior here contains the same past for every ball. The estimates in Lemma~\ref{walk} will be used under the original joint law, averaging also over this past.

As in~\eqref{innovation}, \(W^U(r)=Z_U(r)-\int_0^r m^U(t)\,\D t\) is a vector of independent Brownian motions on \([0,h]\), independent of the past given the marks. With the prior fixed, the integral equation
\begin{equation}\label{inverse}
           Z_U(r)=W^U(r)+\int_0^r\nabla_z\Phi_U(t,Z_U(t))\,\D t
\end{equation}
has a unique measurable solution by Picard iteration. Indeed the Hessian entries are bounded by one, giving a global Lipschitz bound for each finite \(U\).

As the balls increase, for each fixed active \(v\) and time \(r\), martingale convergence and boundedness give \(m_v^U(r)\to m_v(s+r)\) in every finite \(L^p\). Integration yields
\begin{equation}\label{innovationlimit}
          W_v^U(r)\longrightarrow W_v(s+r)-W_v(s)
                          \quad\text{in every finite }L^p .
\end{equation}
These assertions can be read with both sides multiplied by the indicator that \(v\) is active, once the ball contains \(v\). The dependence of the inverse on \(U\) requires a uniform estimate before we can use this convergence.

\subsection{A derivative estimate}

For a fixed prior, perturb \(W^U\) by \(\epsilon\int_0^\cdot g(r)\,\D r\) for \(g\in L^2([0,h],\R^U)\). At zero the derivative of \(Z_o(h)\) is
\(\int_0^h J^U_{o\cdot}(h,r) g(r)\,\D r\), where
\[
 J^U(h,r)=I+\sum_{a\ge1}
       \int_{r<t_1<\cdots<t_a<h} C^U(t_a)\cdots C^U(t_1)
                                     \,\D t_1\cdots\D t_a .
\]
Indeed, for fixed \(U\) the drift is Lipschitz by the Hessian bound, so Gronwall's inequality gives an \(O(|\epsilon|)\) change in the solution in the uniform norm. In the equation for the difference quotient the mean value formula gives an integral of Hessians along the joining segment. By continuity on a compact neighbourhood of the unperturbed path these coefficients converge uniformly to \(C^U(t)\). Another application of Gronwall gives convergence of the quotients to the solution of the linearized equation. Iterating it yields the series above. Its absolute and uniform convergence follows from the entry bounds and the simplex volumes \(h^a/a!\). This gives a derivative bound independent of the driving paths and prior for each finite \(U\).

Let \(D^U\) be the same series at \(r=0\) with entrywise absolute values on each individual covariance matrix. Then \(D^U_{ov}\) bounds both the supremum of \(|J^U_{ov}(h,r)|\) and its total variation as a function of \(r\). For the variation, the domains of integration removed in successive differences are disjoint for each summand. More precisely, for a partition \(r_0<\cdots<r_n\), the difference at step \(k\) for \(a\ge1\) uses only \(r_{k-1}<t_1\le r_k\) up to null sets. Bound the matrix products by the products of their entrywise absolute values and sum the integrals over those disjoint sets. The identity term contributes no variation.

\begin{lemma}\label{row}
For \(0<h\le 1/(4K)\), with \(K\) as in Lemma~\ref{walk},
\[
                \EE\sum_{v\in U}\gamma^{\dist(o,v)}(D^U_{ov})^2\le4 .
\]
The bound is uniform in the batch, restart time and ball.
\end{lemma}
\begin{proof}
Consider the summand with \(a\ge1\) matrices at fixed time arguments. Squaring a row entry and summing over the other endpoint concatenates two paths of \(a\) steps at the same vertex. Reverse the second path using symmetry of each covariance matrix. The geodesic distance to the common endpoint is at most the spanning tree size \(N\) in~\eqref{walksum}. Since the products are nonnegative, we may drop all activity and ball restrictions on indices, retaining the observation schedules. Lemma~\ref{walk} bounds the resulting weighted squared norm in expectation by \(K^{2a}(2a)!\).

Minkowski's inequality in the weighted \(L^2\) space and the simplex volume bound the norm of the full row by
\[
               1+\sum_{a\ge1}\frac{(Kh)^a\sqrt{(2a)!}}{a!}
                     \le1+\sum_{a\ge1}(2Kh)^a\le2 .
\]
\end{proof}

\subsection{Approximation in finitely many Gaussian coordinates}

Conditional on the marks choose an orthonormal basis of \(L^2([0,h],\R^U)\) beginning with the normalized interval indicators on active vertices of \(B_L(o)\), using \(M\) equal intervals at each such vertex. Assume the observation ball contains \(B_L(o)\). Complete by step functions using dyadic subdivisions and the other sites. Denote the basis by \(g_i\), the initial finite list of indices by \(I_0\), and the corresponding coordinates by
\[
                        \xi_i^U=\int_0^h g_i\cdot\D W^U .
\]
They are independent standard normals given \(\cF_s\) and generate the Brownian paths up to completion. In particular the independence is among the coordinates. Each coordinate is a function of \(W^U\).

Put \(Z=Z_o(h)\). With the past fixed, varying coordinate \(i\) by \(u\)
adds \(u\int_0^\cdot g_i(r)\,\D r\) to \(W^U\). Indeed, subtracting its projection on this coordinate from the Brownian path leaves a process independent of that coordinate, determined by all the other ones. To see the latter, expand the interval indicators up to rational times in the basis and use continuity. By the finite inverse~\eqref{inverse}, the derivative of \(Z\) in coordinate \(i\) is therefore
\[
             \partial_i Z=\langle J^U_{o\cdot}(h,\cdot),g_i\rangle_{L^2}.
\]
It is bounded for fixed volume. The bound we will use after averaging does not depend on the volume. By Parseval and Lemma~\ref{row},
\begin{align*}
 \EE\sum_i|\partial_i Z|^2&\le4h,\\
 \EE\sum_{i\notin I_0}|\partial_i Z|^2
       &\le4h\big(\gamma^{-L}+1/M\big).
\end{align*}
For the second inequality the spatial contribution is bounded using the weight in Lemma~\ref{row}. For each remaining vertex the squared time projection error is at most \(h(D^U_{ov})^2/M\). Indeed, on each interval the oscillation is bounded by the variation there, and the sum of the squares of these variations is at most the square of the total variation.

\begin{lemma}\label{normalcell}
For a standard normal the Poincaré inequality
\(\operatorname{Var}(f)\le c\,\EE |f'|^2\)
holds with \(c=1\). For the normal conditioned on any mesh interval
\([k\eta,(k+1)\eta)\), \(k\in\mathbb Z\), \(\eta>0\), it holds with \(c=\eta^2\). Here \(f\) is continuously differentiable with bounded derivative.
\end{lemma}
\begin{proof}
Write \(\phi\) for the standard normal density. On \(x\ge0\), integrate
\[
  |f(x)-f(0)|^2\le x\int_0^x |f'(y)|^2\,\D y
\]
using \(\int_y^\infty x\phi(x)\,\D x=\phi(y)\), and reflect on the other half. For a mesh cell, zero is a grid point. By reflection it suffices to treat the interval from \(a\ge0\) to \(a+\eta\). With \(f(a)\) as comparison constant, the integral after exchanging the order has weight
\[
        \int_y^{a+\eta} (x-a)\phi(x)\,\D x
              \le \eta^2\phi(y) \quad (a\le y\le a+\eta)
\]
by monotonicity on that interval. Divide by the probability of the interval. Comparing with a constant bounds the variance in both cases.
\end{proof}

Fix a mesh \(\eta>0\). Record only \(\lfloor\xi_i^U/\eta\rfloor\) for \(i\in I_0\), writing \(C^U_*\) for this list. Conditional on the past \(\cF_s\) and this list, the coordinates are still independent. Those in the list have their respective interval restrictions of the standard normal law, and the others have their full normal laws. In particular
\begin{equation}\label{gaussianerror}
 \EE\left| Z-\EE[Z\mid \cF_s,C^U_*]\right|^2
 \le 4h\left(\gamma^{-L}+\frac1M+\eta^2\right).
\end{equation}

For a product law the variance is at most the sum of the expected single-coordinate variances with all other coordinates fixed. To see this also for countably many coordinates, expose them in order. The \(i\)-th martingale difference is the conditional expectation, given the first \(i\) coordinates, of the function minus its average in coordinate \(i\) alone. Apply Jensen's inequality, sum squares and use martingale convergence. Apply this argument with Lemma~\ref{normalcell} conditionally to \(Z\), then take expectation over the lists and the entire past. The two derivative estimates give~\eqref{gaussianerror}. We need no uniform bound conditional on a prescribed past.

\subsection{Passage to the full input}

Fix \(L,M,\eta\). Identify the initial coordinates by site and time interval, with only finitely many possible lists of sites according to the marks. By~\eqref{innovationlimit} these coordinates converge in probability to the corresponding coordinates of the full innovations on \([s,s+h]\). Almost surely none of the latter lies on a mesh boundary. Consequently \(C^U_*\) agrees with the limiting list \(C_*\) with probability tending to one.

For a fixed list of sites and a given list of bins \(c\), the conditional probability of these bins given \(\cF_s\) is a positive number \(p_c\) independent of the volume. The associated term of the conditional expectation in~\eqref{gaussianerror} is
\[
     \1_{\{C^U_*=c\}}\,
            \EE[Z\1_{\{C^U_*=c\}}\mid \cF_s]/p_c .
\]
This converges in \(L^2\) to the same term with \(C_*\), by conditional Jensen and the finite fourth moment of \(Z\). This uses the same \(Z\) on the original probability space in every volume. The contribution of a tail of bins to the squared norm is at most \(\EE[Z^2\1_{\{C^U_*\text{ in tail}\}}]\). It is uniformly small by Cauchy--Schwarz and the common distribution of the lists. Thus~\eqref{gaussianerror} passes to the limit with \(C_*\), without a joint independence assumption on the innovations of different volumes.

Let \(L,M\) tend to infinity and \(\eta\) to zero. The \(L^2\) space of the sigma-field generated by \(\cF_s\) and the full innovations on this short interval is closed, so \(Z_o(h)\) is measurable with respect to it. This holds for every site and every smaller positive duration as well. Partition a finite time horizon into finitely many such intervals. Successively recovering their endpoints and a countable dense set of intermediate times gives all observations by continuity. Increasing the horizon over the positive integers recovers every active spin from \(Y_v(n)/n\to X_v\).

\begin{proof}[Conclusion of Proposition~\ref{criterionprop}]
Iterate over the finite number of batches. The spin field is measurable with respect to the marks and innovations, which form independent identically distributed pairs, one at each site. Their joint law with the spins is invariant because the chosen posterior means commute with automorphisms, and hence so do the path integrals in~\eqref{innovation}. Take a measurable version of the spin at a root as a function of the input. For each fixed automorphism preserving the root this function is unchanged almost surely. Average it over Haar probability on the compact root stabilizer and threshold the average at \(1/2\). Fubini gives agreement almost surely, and the new version is invariant under the entire stabilizer. Transport to each vertex, independently of the choice of transporter. This gives the required equivariant factor. Any conflicts on exceptional inputs can be removed by deleting both endpoints of each occupied edge.
\end{proof}

\section{A rational certificate for the starting law}\label{bernstein}

We verify Proposition~\ref{criterionprop} for~\eqref{params} at \(\rho=49999/100000\). The coefficients in Appendix~\ref{coeffs} together with the subdivision rule here specify the whole computation.

Let \(V\) have as columns the three normalized vertices of \(\cD\) in the order following~\eqref{triangle}, and put \(G_0=V^{-1}\). For barycentric coordinates \(X=G_0L\), write
\[
  B_I^k(X)=\binom{k}{i,j,k-i-j}X_1^i X_2^j X_3^{k-i-j},
             \qquad I=(i,j,k-i-j),\quad i,j\ge0,\quad i+j\le k .
\]
Use \(k=3\). The three matrix polynomials \(\widehat H,\widehat S_A,\widehat S_B\) on this basis have the indicated Bernstein coefficients. To obtain \(H(L),S_A(L),S_B(L)\), evaluate the corresponding polynomial at \(X\) and divide by
\[
 f(L)=(L_A+(\pi L)/20)(L_B+3(\pi L)/10)(L_C+3(\pi L)/10),
\]
a homogeneous cubic strictly positive on \(\cD\).

Use independent triples of formal variables \(X,Z\), set \(L=VX,\ z=VZ\), and denote the sums of coordinates by \(s_X,s_Z\). For \(a=z_A,\ b=z_B\), the two right sides of~\eqref{future} and~\eqref{past} have homogeneous numerators
\begin{align*}
 \widehat R&=\rho s_Z\widehat H(X)+(a-s_Z)\widehat S_A(X)
                                 +(b-s_Z)\widehat S_B(X),\\
 \widehat R_0&=\rho((1-q)a+qb)\widehat H(X).
\end{align*}
For the corresponding choice of \(T\), let \(Y=TL,\ t=\pi Y\). Put
\[
 \delta_1=(1,0,-\pi_A/\pi_C)\tr,\qquad
 \delta_2=(0,1,-1)\tr .
\]
Use the first two components of \(tT\delta_i-Y(\pi T\delta_i)\) as the \(i\)-th column of \(D\). Thus \(D=t^2 J_T(L)\) on normalized inputs.

The three tests are positive definiteness on a product of closed coordinate triangles of \(\widehat H(X)\) and, for each of the two kernels and its corresponding numerator \(R\),
\begin{equation}\label{poly}
              t^3 f(Y)R - s_X f(L) D\tr
                                      \widehat H(G_0Y) D .
\end{equation}
On the section \(s_X=s_Z=1\), the latter expression is the right side minus the left side of the relevant inequality multiplied by \(t^3 f(L)f(Y)>0\). This follows by homogeneity of both degree-three polynomials in \(H\) and the displayed Jacobian formula. The extra factor \(s_X\) makes the degrees agree off the section. The bidegrees of these tests are \((3,0),(9,7),(9,7)\).

\subsection{Finite positivity test}

On each triangle the Bernstein basis is nonnegative and sums to one. For each of the three tests expand with rational coefficients and divide each monomial coefficient by the product of the two multinomial coefficients to obtain the Bernstein coefficient matrices. Test every such matrix \(\left(\begin{smallmatrix}x&y\\y&z\end{smallmatrix}\right)\) by \(x>0,\ xz>y^2\). If they all pass, every value of the matrix polynomial is positive definite by convexity.

Otherwise bisect a longest edge of either coordinate triangle that has positive degree. Measure lengths in the original barycentric coordinates, begin with the three unit coordinate vectors in each triangle, and break ties by taking the first edge in cyclic order \(12,23,31\) in the first triangle, then the second. For edge \(ij\) form two children by replacing vertex \(j\) or vertex \(i\) by their midpoint. For each fixed exponent of the third vertex and fixed exponents of the other triangle, arrange a row of coefficient matrices in increasing order of the exponent of \(j\). Replace the row by adjacent averages repeatedly to length one. The new rows are the first entries of the successive rows, starting with the original, and the last entries in reverse order. This midpoint subdivision follows by the binomial theorem in the two coordinates on the edge. All scalings can be cleared with positive integers.

\begin{center}
\begin{tabular}{@{}lrrr@{}}
\toprule
Test & Bidegree & Terminal cells & Maximum depth\\
\midrule
Metric numerator & \((3,0)\)&2&1\\
Unobserved vertex, \eqref{future}&\((9,7)\)&2355&21\\
Revealed zero, \eqref{past}&\((9,7)\)&1&0\\
\bottomrule
\end{tabular}
\end{center}

\begin{proof}[Proof of Proposition~\ref{input}]
The three finite checks just specified give the table above. Code using exact integers and fractions is supplied in \file{stpoly.py} and \file{exact.py}. Thus \(H\) is positive definite and~\eqref{future} and~\eqref{past} hold on the entire product domain. Proposition~\ref{criterionprop} gives the assertion.
\end{proof}

As a separate identity check, \file{independent.py} evaluates the unexpanded formulas directly, summing over the four ordered successor assignments at each vacant vertex. It compares three quadratic forms in directions \((1,0),(0,1),(1,1)\) with the expanded polynomials after clearing denominators. For degree \(n>0\) the grid consists of \((i,j,n-i-j)/n\) with nonnegative integer entries in the numerator. For degree zero one point suffices. The grid determines a degree-\(n\) polynomial on the section. Indeed on the row \(i=0\), vanishing at all \(n+1\) points gives vanishing on that line. Factor out the first coordinate, use the next row and continue. Apply this argument in each group of variables. The check of these identities and the proof of positivity by subdivision have distinct purposes.

\paragraph{How close is the inequality?}
As a diagnostic, subtract \(\delta H(L)\) from the respective right sides in~\eqref{future} and~\eqref{past}. In~\eqref{poly} this replaces the corresponding \(R\) by \(R-\delta s_Z\widehat H(X)\). With \(\delta=3/20000\) and \(1/20\), respectively, the differences remain positive definite on the entire domain. The same test gives \(3829\) cells of maximum depth \(28\) and one cell of depth zero. For comparison, larger subtractions of \(1/6250\) and \(7/125\), respectively, fail. In the square coordinates of Section~\ref{cross}, the determinant becomes negative at
\[
      (42049,38941,47486,100000)/100000
      \qquad\text{and}\qquad (0,1,0,1)
\]
respectively. Both comparisons are rational checks in \file{reserve.py}. They quantify the small margin of~\eqref{future} for this particular metric. The subdivision depth is a feature of the certificate and the chosen algorithm.

\section{How to reproduce the computation}\label{reproduce}

The ancillary files contain the complete decision rule and programs to produce and check the numerical witnesses. The distinction between choosing a rule and verifying one is useful here. A rule consists of the starting law, the twelve tables and the two deterministic updates. A witness supplies boxes and contraction vectors for that rule, specifying the fixed points to use. We make no assertion about solutions outside the given boxes. The search code may use floating point arithmetic. The tests on the witnesses use only integer and rational operations.

\subsection{The policy file}

Decode \file{policy.txt} as Base64, then decompress the resulting XZ stream. Integers in the decompressed byte string are unsigned, least significant byte first. The twelve tables follow each other in order. Set \(D=2^{60}\). Each table starts with its number of listed stars in four bytes.

The first table next has five code bytes, in the order occupied centre, then vacant centre with zero through three occupied neighbours. Every later table has \(24n\) code bytes where \(n\) is the preceding number of listed stars. In either case the current list consists of the nonzero codes in increasing order of their byte positions. Use zero-based indices throughout. For a preceding star of index \(i\), preceding action \(a\in\{0,1,2\}\), and preceding incoming mask \(k\in\{0,\ldots,7\}\), the new position is
\[
                            (8a+k)n+i .
\]
To define the mask order, encode port types \(00,10,01\) by integers \(0,1,2\), respectively. These codes are in the order \(A,C,B\) of the path states. Update a port code \(d\) to \(4d+2b+c\) with sent bit \(b\) and received bit \(c\). Order the old ports by increasing code, sorting the received bits in increasing order within each tie. The first port supplies the least significant bit of the mask. This gives increasing new port codes by~\eqref{loss}.

Code zero means permanent omission. Codes \(1,2,3\) prescribe respectively actions \(0,1,2\) with certainty. For each code \(4\) there is one pair of eight-byte integers \(F,S\) after the array of codes for that table, in the order the codes were encountered. Set \(f_t=F/D,\ s_t=S/D\). Thus a listed code \(1\) and an omitted code \(0\) have different continuations.

The file \file{guesses.txt} contains coarse starting values for numerical iteration. Changing the guesses has no effect on the policy. The search program \file{generate.py} reconstructs the tables and uses Newton corrections and sparse linear solves to propose boxes. In particular a positive approximate solution of \((I-J)v=\1\) is useful for choosing widths when a marginal map is close to losing stability. The program uses \file{kernels.cpp} for the floating point arithmetic in the last two passes. The integer checker directly enumerates the bit arrays for these passes.

\subsection{Verification of the tables}

The table text starts with the seven integers
\[
    3\quad 5\quad 740000776600300000\quad 0\quad 576\quad 60\quad 12.
\]
Reading the third field as three six-digit blocks in millionths gives \(q,u,h\), with \(u\) as in Section~\ref{start}, \(h=3/10\) and \(w_0=(1-q)(1-u)h\). Here \file{verify.cpp} uses the field only as a fixed identifier, testing it for equality. Its starting probabilities are specified independently by~\eqref{params}.

Here is a specification of the checks in \file{verify.cpp}. Put \(M=2^{576}\). On the first twelve passes all mass and probability endpoints are represented by integers in units of \(1/M\). Each listed history is checked for its parent, action, sorted child port codes, and uniqueness. Port lists must be in strict order and closed under reversal. The probability bounds of each old port are used in~\eqref{multiply}, multiplying the old mass and both bit probabilities before rounding outwards. For~\eqref{starprod} use the old star mass, the action probability, three bit probabilities and the integer orbit multiplier. Round the product down or up by integer division. Require positive lower endpoints of all stored masses. These computations use the full marginal law in~\eqref{multiply}, even when some vertices have been omitted.

For example, write \(W_t\) and \(M_e\) for the scaled star and port masses, \(F_t,S_t\) for the scaled action probabilities, and \(X_i\) for the scaled probability of an incoming zero. The numerator for the incoming probability in units of \(1/M\) at port \(e\) is
\[
        \sum_{t,i:\,e_i=e\st}
                   W_t(S_t M^2+F_t X_j X_k),\qquad \{i,j,k\}=\{1,2,3\}.
\]
Divide by \(3 M_e D M\). For a lower bound take all numerator factors at their lower endpoints and the denominator at its upper endpoint. Reverse these choices for the upper bound, capping it at one. For the upper derivative test replace the expression in parentheses by \(F_t(X_jv_{e_k}+v_{e_j}X_k)\), using upper bounds for the \(X\)'s. Compare with \(v_e\) times the lower denominator before division. These are precisely~\eqref{check1}.

\subsection{Verification of the final passes}

Continue to use the table-twelve masses in units of \(1/M\). For the history coordinates use units of \(1/D\). Start by rounding the table-twelve incoming probability endpoints outwards onto this grid. At each step propagate the prefix bounds \(\ell,h\) by~\eqref{extend}, with the zero-response lower bound clipped at zero. The witness gives a centre \(x_E\in[0,1]\) and a positive radius \(v_E\le1\) on this grid. Use the same radii as the test vector in~\eqref{check2} and set
\[
          a_E=\min(\ell_E,(x_E-v_E)_+),\qquad
          b_E=\min(h_E,x_E+v_E).
\]
For a contribution to~\eqref{historymap} the integer numerator is the product of the scaled star mass, scaled action probability and two scaled zero-response bounds. The denominator for an answer in grid units is \(3M_e D^2\). For the derivative apply the product rule to the two response factors. Compare by cross multiplication. Within one star, action and target port, at most 32 arrays contribute. Thus the sum of the two-factor products is at most \(32D^2\), and its directional derivative in integer units is at most \(64D^2\). Both fit in unsigned 128-bit integers. All subsequent weighted sums use arbitrary precision.

For the vertex term, the same grouped numerators give the partial derivatives of the cubic polynomial \(Z\), indexed by the port at the centre, before reversal. Multiplication by the third zero-response factor and summation counts each term three times. This gives the direct bounds and \(U\) in~\eqref{sharper}. The edge sum is evaluated in both directions. The integer lower numerator for~\eqref{sharper} is compared with \(22/49\) by cross multiplication using the common denominator \(6MD^4\). The direct test~\eqref{direct} is kept separately.

\subsection{Execution}

The commands and file formats are in \file{README.txt}. Use the two witness files in the full review archive or generate new ones from the ancillary files. Run
\[
  \file{python3 check.py all tables.gz tail.txt}
\]
in the ancillary directory, adjusting the two paths as needed. This checks the policy, matrix certificate, short example and all fourteen passes. The numerical proof requires no simulation.

The lengths and digests in \file{reference.txt} identify the uncompressed reference streams. Their first 63 port records agree with \file{prefix.txt}. In the output of \file{verify.cpp} column five gives the contraction bound rounded up in units of \(10^{-12}\). Columns six and seven for each final pass give direct bounds rounded outwards in units of \(10^{-15}\). Even increasing the last direct lower estimate by one unit leaves it below \(22/49\). The script \file{reference.py} checks these diagnostics. A new valid witness may give different estimates.

\subsection{Checks using different representations}\label{cross}

The following checks are optional. They start from the same mathematical data as the main computation.

\paragraph{Changing the domain for the matrix test.}
The program \file{cube.py} reads the integer triples from the appendix in the source of this article. Independently for each likelihood, parameterize the triangle by the unit square via
\[
           (u,v)\mapsto V\big((1-u)(1-v),(1-u)v,u\big)\tr .
\]
This covers the whole closed triangle. For each of the two kernels compute the difference of the right and left quadratic forms of~\eqref{future} or~\eqref{past}, using normalized likelihoods. The program sums over the successor and side spins, differentiates the normalization in each tested direction and reconstructs the matrix by polarization. Multiply the result by \(t^3 f(L)f(Y)\). By~\eqref{poly}, the degrees in the four square coordinates are bounded separately by \(9,9,7,7\). The metric test uses \(f(L)H(L)\) with degrees bounded by \(3,3\).

For degree bound \(n\), sample at \(i/n\) for \(0\le i\le n\). Invert the evaluation matrices for the univariate Bernstein bases over the rationals, one axis at a time. This gives all the coefficients since the nodes are distinct and the polynomial degrees are bounded separately. Use the same positive definiteness criterion as before, now bisecting the coordinate intervals cyclically. In one variable the \(k\)-th coefficient on the left half is \(2^{-k}\sum_{j=0}^k\binom{k}{j}A_j\), where \(A_j\) are the original coefficients. Reverse indices and the resulting list for the right half. This calculation gives respectively \(3,719,1\) terminal boxes at maximum depths \(2,19,0\). All tests concern whole cells, including their boundaries.

\paragraph{Counting messages.}
Given certified intervals, \file{edge_count.cpp} skips the star rows and evaluates~\eqref{edgeonly} with outward rounding. It uses~\eqref{multiply} at scale \(2^{60}\) for the port masses and exchanges the two bits in every digit to find the opposite port. This monotone calculation checks the conversion from marginals to density, assuming the box and contraction tests.

To try smaller radii at fixed centres, recheck both passes of~\eqref{check2}, propagating the new bounds from the first to the second. For each fixed true prefix the new box is contained in the old one. Uniqueness in the old box shows inductively that the same solutions have been bounded.

\paragraph{Reconstructing the equations from the policy.}
A second implementation of all fourteen tests is supplied in \file{ports.py} and \file{ports.cpp}. It discards every star declaration in the witness and reads the decisions from \file{policy.txt}. For a port \(e\) before round \(d\), write \(e_r\) for its prefix before round \(r\) and \(c_r\) for its incoming bit then. Form
\[
  U(e)=\prod_{r<d} B_{p_{e_r}}(c_r),\qquad
  \mu_e=\mu_{e_1} U(e)U(e\st).
\]
Here \(p_{e_r}\) comes from round \(r\). For a listed star let \(\omega\) be the mass of its specified initial spin assignment and \(A\) the product of the probabilities of its past central actions at their respective histories. By repeated use of~\eqref{starprod} the current star mass is
\[
      \omega A\,\frac{3!}{\prod_e n_e!}
                    \prod_{i=1}^3 U(e_i'),
\]
where \(e_i'\) are the three current arms and \(n_e\) their multiplicities. Indeed the orbit factors telescope because every new type retains the previous type. These products follow from the conditional updates and do not assume independence across rounds.

In a term of~\eqref{map} with inspected arm \(e\st\), cancel \(U(e\st)\) against the identical factor in the denominator. The remaining factors on the two other arms and \(U(e)\) are bounded on a \(2^{-640}\) grid with outward rounding. The same cancellation applies to the base masses in~\eqref{historymap}. The program uses exact central action products and directly enumerates incoming words on the three arms in the last two passes. On the reference witness, replace each of the last two radius arrays by \(\lceil 3v/4\rceil\) in integer units, propagating the new bounds and checking all inequalities again. This is the \file{--nested} option. Equation~\eqref{edgeonly} alone then gives
\[
                  22/49 < s < 448980/10^6 .
\]
This check requires neither~\eqref{gradient} nor the estimate~\eqref{sharper}. It shares the analytic realization and the decision rule with the first calculation.

In \file{controls.py}, two test rules permanently omit all vacant centres. All occupied centres become free in each final pass and receive only zeros. Both programs enclose \(37/87\) and reject \(22/49\). The script also tests corrupted input records.

\clearpage
\appendix
\section{The coefficient matrices}\label{coeffs}

For each of the three polynomials in Section~\ref{bernstein}, the row indexed by \(I\) specifies the symmetric matrix multiplying \(B_I^3\). Divide the three entries by \(10^{12}\). These are the integers in \file{star_74.txt}, in the same order. The first line of that file contains \(q,(w_1+w_2)/(1-q),w_0,3,\rho,10^{12}\). All four \(w_i\) are recovered using the two identities following~\eqref{params}.

\begin{center}
\small
\renewcommand{\arraystretch}{1.04}
\begin{tabular}{@{}crrr@{}}
\toprule
\(I\)&Entry \(11\)&Entry \(12\)&Entry \(22\)\\
\midrule\multicolumn{4}{@{}l}{\(\widehat H\)}\\[1pt]
\((0,0,3)\)& \(498104998139\) & \(459723336166\) & \(1203512720103\)\\
\((0,1,2)\)& \(864186415157\) & \(815174582391\) & \(1005641727776\)\\
\((0,2,1)\)& \(1570845798502\) & \(1912804941933\) & \(3912787873561\)\\
\((0,3,0)\)& \(438332565068\) & \(1021695074552\) & \(2828321228508\)\\
\((1,0,2)\)& \(169760995426\) & \(565600316163\) & \(1924991020723\)\\
\((1,1,1)\)& \(933948425598\) & \(1899091481350\) & \(3611799555545\)\\
\((1,2,0)\)& \(474386063773\) & \(902087454522\) & \(3813125569405\)\\
\((2,0,1)\)& \(1890579605745\) & \(3170891775542\) & \(6007546787126\)\\
\((2,1,0)\)& \(253375641564\) & \(910112956467\) & \(3073304280151\)\\
\((3,0,0)\)& \(400860338297\) & \(962051764006\) & \(2966232225810\)\\
\midrule\multicolumn{4}{@{}l}{\(\widehat S_A\)}\\[1pt]
\((0,0,3)\)& \(-522945554969\) & \(-693316279903\) & \(-551216770292\)\\
\((0,1,2)\)& \(158339195851\) & \(365342198463\) & \(490220990399\)\\
\((0,2,1)\)& \(244803810877\) & \(105251745430\) & \(-416026285434\)\\
\((0,3,0)\)& \(-101192048877\) & \(-92099368611\) & \(186062540849\)\\
\((1,0,2)\)& \(238276011905\) & \(412572122070\) & \(66330061707\)\\
\((1,1,1)\)& \(-685859863977\) & \(-1206106534909\) & \(-1163854940054\)\\
\((1,2,0)\)& \(241342342437\) & \(442628596864\) & \(325623136414\)\\
\((2,0,1)\)& \(12919295282\) & \(-255584108038\) & \(-165790170425\)\\
\((2,1,0)\)& \(-163363945685\) & \(-238450479343\) & \(-905207323778\)\\
\((3,0,0)\)& \(70820542932\) & \(14690433996\) & \(-249442479308\)\\
\midrule\multicolumn{4}{@{}l}{\(\widehat S_B\)}\\[1pt]
\((0,0,3)\)& \(-351166326147\) & \(-538999468892\) & \(-758404352422\)\\
\((0,1,2)\)& \(87296986527\) & \(15778666547\) & \(-44349224390\)\\
\((0,2,1)\)& \(925631433256\) & \(581218772833\) & \(-843455029532\)\\
\((0,3,0)\)& \(-70522045269\) & \(-107350051611\) & \(-12506482775\)\\
\((1,0,2)\)& \(-186710063530\) & \(-188324165692\) & \(-840383283274\)\\
\((1,1,1)\)& \(-589619536885\) & \(-1404880107871\) & \(-2148280424989\)\\
\((1,2,0)\)& \(127835073941\) & \(89125090090\) & \(-811438591859\)\\
\((2,0,1)\)& \(-260729723028\) & \(-956832113933\) & \(-2123585108003\)\\
\((2,1,0)\)& \(-35206386406\) & \(-205148807490\) & \(-1250157685621\)\\
\((3,0,0)\)& \(21747192025\) & \(-92229271355\) & \(-473246726229\)\\
\bottomrule
\end{tabular}
\end{center}

\clearpage
\section*{Use of AI tools}
Building on previously unpublished partial results and ideas, we used ChatGPT and Claude models for this paper. The authors take full responsibility for the entire content of the paper and its supplementary material.

\end{document}